\documentclass[11pt]{article}
\usepackage{graphicx,ifthen,color,algorithm,palatino}
\usepackage{amsmath,amsthm,amssymb,amsfonts,verbatim}
\usepackage{mathrsfs,accents,setspace}
\usepackage{subcaption,caption}
\usepackage{multirow,makecell}
\usepackage{placeins}
\usepackage[authoryear]{natbib}
\usepackage{hyperref}
\usepackage{soul}
\newtheorem{lemma}{Lemma}[section]
\usepackage{threeparttable}
\usepackage{booktabs}
\usepackage{caption}
\usepackage{algpseudocode}
\theoremstyle{definition}
\newtheorem{assumption}{Assumption}
\newtheorem{theorem}{Theorem}[section]
\theoremstyle{remark}
\newtheorem{remark}{Remark}
\newboolean{ShowFigures}
\newboolean{UnBlinded}
\newboolean{DoubleSpaced}
\setboolean{ShowFigures}{true}
\setboolean{UnBlinded}{true}
\setboolean{DoubleSpaced}{true}
\def\ba{\boldsymbol{a}}

\def\bh{\boldsymbol{h}}

\def\bx{\boldsymbol{x}}
\def\by{\boldsymbol{y}}

\def\bH{\boldsymbol{H}}

\def\bJ{\boldsymbol{J}}
\def\bK{\boldsymbol{K}}

\def\bX{\boldsymbol{X}}
\def\bY{\boldsymbol{Y}}

\def\btheta{\boldsymbol{\theta}}

\def\bOmega{\boldsymbol{\Omega}}

\def\mO{\mathcal{O}_{P^n_0}}
\def\mo{o_{P^n_0}}
\def\KL{\mathrm{KL}}

\newcommand{\MainTheoremStatement}{%
Suppose that Assumptions~\ref{ass:KL}--\ref{ass:prior_second_moment}
hold. Let $M_n=\sqrt{c_0\log n}$ for some fixed constant
$c_0>0$. Then, if $d=o(n^{1/3}/\log n)$,
\[
\mathcal{D}\!\left(
q_{n,\widehat{\btheta},(1)}(\bh)
\;\Vert\;
\pi_n(\bh)
\right)
=
\mO\left(\frac{d^4}{n^2}\right),
\]
where $\mathcal{D}$ denotes any of the KL, reverse KL
or $\alpha$-divergences with $\alpha\in(0,1)$.
}

\newcommand{\MainTheoremStatementt}{%
Suppose that Assumptions~\ref{ass:KL}--\ref{ass:mode},
\ref{ass:prior_tail}-- \ref{ass:bound1} hold for a fixed
integer $m\geq1$. Let $M_n=\sqrt{c_0\log n}$ for some fixed constant $c_0>0$. Then, if $d=o(n^{1/3}/\log n)$,
\[
\mathcal{D}\!\left(
q_{n,\widehat{\btheta},(m)}(\bh)
\;\Vert\;
\pi_n(\bh)
\right)
=
\mO\left(
\frac{M_n^{12m}d^{6m}}{n^{2m}}
\right),
\]
where $\mathcal{D}$ denotes any of the KL, reverse-KL, or $\alpha$-divergences.
}

\begin{document}

\ifthenelse{\boolean{DoubleSpaced}}{\setstretch{1.5}}{}

\centerline{\Large\bf A Unified Divergence Analysis and a Higher-Order}
\vskip4mm
\centerline{\Large\bf Family for Skew-Symmetric Posterior Approximations}
\vskip7mm
\ifthenelse{\boolean{UnBlinded}}{
\centerline{\normalsize\sc By Yuekun Ma, Weichang Yu}
\vskip5mm
\centerline{\textit{University of Melbourne}}}{}
\vskip6mm
\centerline{\today}

\vskip6mm

\centerline{\large\bf Abstract}
\vskip2mm

{We develop a unified theoretical framework for analysing the
accuracy of skew-symmetric posterior approximations, motivated
by the results of \citet{pozza2026skew}. Using a variance-based
approach, we establish a sharper error bound of order
$\mO(d^4/n^2)$ for the Kullback--Leibler ($\mathrm{KL}$),
reverse-$\mathrm{KL}$, and $\alpha$-divergences, independently
of and concurrently with the recent work of
\citet{2026arXiv261212017P}. A distinctive feature of our
framework is its applicability to symmetric components with
polynomial corrections of arbitrarily high order.
Building on this framework, we develop a family of higher-order
skew-symmetric approximations whose symmetric components admit
finite-mixture representations of semi-nonparametric densities.
Under suitable regularity conditions, the proposed family achieves
arbitrarily high even-order convergence rates, up to logarithmic
factors, without imposing a more restrictive dimensional growth
condition.
}


\section{Introduction}

Intractable posterior distributions pose a fundamental challenge in Bayesian inference. While Markov chain Monte Carlo methods can be computationally demanding, deterministic approaches, including the Laplace approximation, variational Bayes and expectation propagation, have been widely adopted as scalable alternatives. These methods often yield Gaussian approximations to the posterior distribution, thereby facilitating optimisation and inference. However, when the true posterior distribution is appreciably skewed, explicitly accounting for posterior skewness can substantially improve approximation accuracy relative to the corresponding Gaussian approximations \citep{fasano2022scalable, durante2024skewed}. Moreover, failure to capture such skewness may lead to non-negligible errors in posterior mean estimation \citep{durante2024skewed}. Recent work by \citet{pozza2026skew} introduced a general skew-symmetric construction for improving symmetric posterior approximations. Their construction modifies a symmetric approximation through a skewness correction ratio designed to reproduce the asymmetry of the target posterior while preserving tractability. In particular, when the symmetric component is the Gaussian Laplace approximation from the Laplace method, their first skew-symmetric approximation, denoted by $q_{n,\btheta_{\mathrm{MAP}},(1)}$, provides a substantial improvement over the corresponding unperturbed Gaussian approximation.

\citet{pozza2026skew} established asymptotic error bounds for
$q_{n,\btheta_{\mathrm{MAP}},(1)}$ under total variation distance,
$\alpha$-divergences, $\mathrm{KL}$ divergence, and
reverse-$\mathrm{KL}$ divergence. For the latter three divergences,
their Theorem~3 yields the upper bound $\mO(d^3M_n^{c_3}/n)$,
where $d$ denotes the parameter dimension,
$M_n=\sqrt{c_0\log n}$ for a fixed constant $c_0>0$, and
$c_3=6$ as can be deduced from their proofs. Here and throughout,
$P_0^n$ denotes the true underlying distribution of the data
$\bY_{1:n}$, and $\mO(\cdot)$ and $\mo(\cdot)$ denote the
stochastic order and stochastic little-o notation under $P_0^n$,
respectively. Thus, for fixed $d$, the bound corresponds to a convergence
rate of order $n^{-1}$, up to a logarithmic factor. Moreover, a closer examination of their proof reveals
that the error bounds vanish under the dimensional growth
condition $d=o(n^{1/3}/\log n)$. Their numerical results, however, indicate substantially faster
decay of both the $\mathrm{KL}$ and reverse-$\mathrm{KL}$
divergences than suggested by the theoretical bounds.
In particular, the empirical slopes of the log-divergence
against $\log n$ are close to $-2$ for the $\mathrm{KL}$
divergence and even more negative for the reverse-$\mathrm{KL}$
divergence. These empirical findings led \citet{pozza2026skew}
to conjecture that sharper asymptotic bounds may be attainable
for both divergences.

In this note, we develop a unified theoretical framework
for establishing sharper error bounds for skew-symmetric
posterior approximations. For their first
approximation $q_{n,\btheta_{\mathrm{MAP}},(1)}$, we establish
an improved error bound of order $\mO(d^4/n^2)$ for the
$\mathrm{KL}$, reverse-$\mathrm{KL}$, and $\alpha$-divergences
under their original assumptions, supplemented by a mild
prior moment condition to accommodate a growing parameter
dimension. The key to our analysis is a general variance-based
divergence inequality derived from the cumulant generating
function of the local log-density remainder. More importantly, our theoretical
framework is not restricted to Gaussian symmetric components.
Through a more general argument based on uniform control
of the local log-density remainder, we establish an alternative
bound of order $\mO(d^6M_n^{12}/n^2)$ for the first approximation
and a sharper bound of order $\mO(d^{12}M_n^{24}/n^4)$
for the second approximation of \citet{pozza2026skew}. Building on this general framework, we extend
their first and second approximations to a family of
higher-order skew-symmetric approximations indexed by an
integer $m\geq1$, allowing for polynomial corrections of
arbitrarily high order in the symmetric component.
The resulting symmetric components admit finite-mixture
representations of the semi-nonparametric (SNP) densities
introduced by \citet{gallant1987semi}, establishing a
connection between higher-order posterior approximations
and classical SNP density representations. Under suitable
regularity conditions, we establish a unified error bound
of order $\mO(d^{6m}M_n^{12m}/n^{2m})$ for all three
divergences. Thus, by systematically refining the symmetric
component while retaining the original skewing function,
our framework provides a general construction for achieving
arbitrarily high even-order convergence rates, up to
logarithmic factors, without imposing a more restrictive
dimensional growth condition.

Closely related to our work is the recent preprint of
\citet{2026arXiv261212017P}, developed independently of
and concurrently with the present paper. They establish
sharper error bounds for the first skew-symmetric approximation
of \citet{pozza2026skew}, exploiting an effective dimension
$p\leq d$. Up to model-dependent terms, their bounds for
the total variation distance, $\mathrm{KL}$ divergence and
$\alpha$-R\'enyi divergence are of order $\mO(p^2/n)$,
$\mO(p^4/n^2)$ and $\mO(p^4/n^2)$, respectively, while
their reverse-$\mathrm{KL}$ bound is of order
$\mO(\min\{d^2/n,d^5/n^2\})$, up to model-dependent and
logarithmic factors. They also introduce a skew-cosh Laplace
approximation incorporating a hyperbolic cosine correction
to the Gaussian component. Their proof strategy is
fundamentally different from ours, relying on functional inequalities,
particularly the log-Sobolev inequality, to control the
divergences through the Fisher divergence, exploiting
expansions of the gradient of the local log-density ratio
under a local strong log-concavity assumption.

\section{Main Result}

We first introduce some notation. Let $Y_{1:n}=(Y_1,\ldots,Y_n)\sim P_0^n$, and let $\{P_{\btheta}^n:\btheta\in\Theta\}$, with $\Theta\subseteq\mathbb R^d$, denote the statistical model. Let $\btheta_0=\arg\min_{\btheta\in\Theta}\KL(P_0^n\Vert P_{\btheta}^n)$ denote the KL projection of $P_0^n$ onto the model. For the observed data, let $L_n(\btheta)$ and $\ell_n(\btheta)=\log L_n(\btheta)$ denote the likelihood and log-likelihood, respectively, and let $\pi(\btheta)$ and $\pi_n(\btheta)$ denote the prior and posterior densities. We write $\widehat\btheta=\arg\max_{\btheta\in\Theta}\{\ell_n(\btheta)+\log\pi(\btheta)\}$ for the posterior mode, and $\bJ_{\widehat\btheta}=-\nabla^2\{\ell_n(\btheta)+\log\pi(\btheta)\}|_{\btheta=\widehat\btheta}$ for the negative Hessian of the log-posterior at $\widehat\btheta$. Following \citet{pozza2026skew}, let $\bar\pi_{n,\widehat\btheta}(\btheta)=\{\pi_n(\btheta)+\pi_n(2\widehat\btheta-\btheta)\}/2$ denote the symmetrised posterior about $\widehat\btheta$, and let $\bar q_{n,\widehat\btheta,(1)}(\btheta)=\phi_d(\btheta;\widehat\btheta,J_{\widehat\btheta}^{-1})$ denote its Gaussian Laplace approximation. The associated skewing function is
\[
w_{n,\widehat\btheta}(\btheta)
=
\frac{\pi(\btheta)L_n(\btheta)}
{\pi(\btheta)L_n(\btheta)+
\pi(2\widehat\btheta-\btheta)L_n(2\widehat\btheta-\btheta)}.
\]
The resulting skew-symmetric approximation is $q_{n,\widehat\btheta,(1)}(\btheta)=2\bar q_{n,\widehat\btheta,(1)}(\btheta)w_{n,\widehat\btheta}(\btheta)$. Furthermore, set $\bh=\sqrt n(\btheta-\widehat\btheta)$, $\widehat \bOmega^{-1}=\bJ_{\widehat\btheta}/n$ and $M_n=\sqrt{c_0\log n}$, and define the sets
$\widetilde{\bK}_n=\{\btheta:\|\sqrt{n}(\btheta-\widehat{\btheta})\|
<2M_n\sqrt{d}\}$. The corresponding densities on the $\bh$-scale are
\[
\bar\pi_{n,\widehat\btheta}(\bh)
=
n^{-d/2}\bar\pi_{n,\widehat\btheta}
\left(\widehat\btheta+\frac{\bh}{\sqrt n}\right),
\qquad
\bar q_{n,\widehat\btheta,(1)}(\bh)
=
\phi_d(\bh;\mathbf{0},\widehat\bOmega).
\]
Similarly, let $\pi_n(\bh)$ and $q_{n,\widehat\btheta,(1)}(\bh)$ denote the corresponding posterior and approximation densities on the $\bh$-scale, respectively. In addition, $\bar\pi_{n,\widehat\btheta}^{\widetilde{\bK}_n}$ and $\bar q_{n,\widehat\btheta,(1)}^{\widetilde{\bK}_n}$ denote the corresponding densities truncated and renormalised on $\widetilde{\bK}_n$. We refer to $\KL(q_{n,\widehat\btheta,(1)}(\bh)\Vert\pi_n(\bh))$ and $\KL(\pi_n(\bh)\Vert q_{n,\widehat\btheta,(1)}(\bh))$ as the KL and reverse-KL divergences, respectively. The proof of the following theorem relies on the assumptions
of \citet{pozza2026skew}, supplemented by an additional prior
moment condition, which we discuss below. Throughout the proof, we let $\widetilde{A}_{n,5}$ denote the intersection of
$\widetilde{A}_{n,0}$ and the event on which the uniform
boundedness conditions in Assumption~\ref{ass:bound} hold.

\begin{assumption}
\label{ass:KL}
For every sample size $n\in\mathbb{N}$, the data $Y_{1:n}$
are realisations from a sequence of random variables $\bY_{1:n}$
having true underlying distribution $P_0^n$ which may not be
necessarily included within the parametric family
$\{P_{\btheta}^n,\btheta\in\Theta\}$ defining the assumed model
with log-likelihood $\ell_n(\btheta)$. Furthermore, the
KL projection $P_{\btheta_0}^n$ of $P_0^n$ into
$\{P_{\btheta}^n,\btheta\in\Theta\}$, is unique.
\end{assumption}

\begin{assumption}
\label{ass:prior_bound}
The log-prior density $\log\pi(\btheta)$ is four times continuously
differentiable in a neighbourhood of $\btheta_0$, with
$0<\pi(\btheta_0)<\infty$.
\end{assumption}

\begin{assumption}
\label{ass:global_seperation}
For any sequence $M_n\to\infty$, there exists a constant $c_1>0$ such that
\[
P_0^n\left\{
\sup_{\|\btheta-\btheta_0\|>M_n\sqrt{d/n}}
\frac{\ell_n(\btheta)-\ell_n(\btheta_0)}{n}
<
-\frac{c_1M_n^2d}{n}
\right\}
\longrightarrow 1.
\]
\end{assumption}

\begin{assumption}
\label{ass:mode}
The posterior mode $\widehat\btheta$ satisfies
$\mathbb E_0^n\|\widehat\btheta-\btheta_0\|^2=\mathcal O(d/n)$.
\end{assumption}

\begin{assumption}
\label{ass:bound}
For some constants $\bar\eta_1,\bar\eta_2>0$, the event
$\widetilde A_{n,0}
=
\{\lambda_{\min}( \bJ_{\widehat\btheta}/n)>\bar\eta_1\}
\cap
\{\lambda_{\max}(\bJ_{\widehat\btheta}/n)<\bar\eta_2\}$
satisfies $P_0^n(\widetilde A_{n,0})=1-o(1)$.
Moreover, for some constants $\delta,L>0$, the bounds
$\|\ell_n^{(3)}(\btheta)/n\|<L$,
$\|\ell_n^{(4)}(\btheta)/n\|<L$ and
$\|(\log\pi)^{(2)}(\btheta)\|<L$
hold uniformly over
$B_\delta(\widehat\btheta)
=
\{\btheta\in\Theta:\|\btheta-\widehat\btheta\|<\delta\}$
with $P_0^n$-probability tending to one, where $\|\cdot\|$ denotes the
spectral norm.
\end{assumption}

\begin{assumption}
\label{ass:prior_tail}
There exist constants $c,M>0$ such that
$|\log \bar\pi_n(h)|\leq c\|\bh\|^M\vee 1$, where $\bh=\sqrt n(\btheta-\widehat\btheta)$.
\end{assumption}

\begin{assumption}
\label{ass:prior_second_moment}
For some constants $\zeta,C_6>0$ independent of $n$ and $d$,
the prior density $\pi$ satisfies
\begin{equation}
\label{eq:prior_second_moment}
\int_\Theta
\|\btheta-\btheta_0\|^{M\vee2}
\pi(\btheta)\,d\btheta
=\mathcal{O}(d^\zeta),
\qquad
\pi(\btheta_0)\geq e^{-C_6d},
\end{equation}
where $M$ is the constant specified in
Assumption~\ref{ass:prior_tail}.
\end{assumption}

The additional prior moment condition in
Assumption~\ref{ass:prior_second_moment} is motivated by
Corollary~2.5 of \citet{durante2024skewed}, which assumes
the finiteness of the $k$th moment of the prior.
In controlling the contributions to the $\mathrm{KL}$ and
reverse-$\mathrm{KL}$ divergences from outside
$\widetilde{\bK}_n$, \citet{pozza2026skew} invoke the
display immediately following~(B.8) of
\citet{durante2024skewed}, whose derivation relies on this
moment condition. Thus, for fixed $d$, a finite prior
moment condition is implicitly employed in their proof,
although it is not explicitly stated among their assumptions.
To accommodate a growing parameter dimension,
Assumption~\ref{ass:prior_second_moment} further requires
that the prior moment of order $M\vee2$ grows at most
polynomially with $d$ and that the prior density at
$\btheta_0$ decays at most exponentially with $d$.
Together, these conditions ensure that the contribution
of the prior does not offset the exponential likelihood
decay in the far-tail region provided by
Assumption~\ref{ass:global_seperation}, thereby facilitating
control of the tail contributions to the divergences.
For a fixed prior and fixed parameter dimension,
Assumption~\ref{ass:prior_second_moment} reduces to the
finiteness of the prior moment of order $M\vee2$ and
the positivity of $\pi(\btheta_0)$.

We briefly compare the assumptions adopted in our analysis
with those of \citet{2026arXiv261212017P}.
Assumption~\ref{ass:global_seperation} requires uniform
likelihood separation, whereas their Assumption~3 requires
separation integrated with respect to the prior.
The former implies the latter over the same tail region,
but the converse does not generally hold.
Regarding tail regularity, Assumption~\ref{ass:prior_tail}
imposes polynomial control on the log-density of the
symmetrised posterior, whereas their Assumption~6 imposes
such control directly on the original posterior outside
the central ellipsoid.
Moreover, their Assumption~7 imposes a prior mass condition
to establish a lower bound on the posterior normalising
constant, facilitating posterior contraction under their
integrated likelihood separation condition.
For the reverse-$\mathrm{KL}$ divergence, their
Proposition~3.3 further imposes a dimension-dependent
prior moment condition.
In our analysis, Assumption~\ref{ass:prior_second_moment}
instead controls the growth of the prior moment of order
$M\vee2$ and the decay of the prior density at $\btheta_0$,
which, together with uniform likelihood separation,
ensures that the contributions of the reverse-KL divergence from
the far-tail region are asymptotically negligible.

The two analyses also differ in the regularity conditions
underlying their respective proof strategies.
Their Assumption~10 ensures local strong log-concavity
of the posterior, enabling the use of the log-Sobolev
inequality to control the $\mathrm{KL}$ divergence through
the Fisher divergence.
Our approach instead controls the divergences through
the variance of the local log-density remainder,
without invoking a log-Sobolev inequality for the posterior.
In particular, the local contributions to both the
$\mathrm{KL}$ and reverse-$\mathrm{KL}$ divergences are
controlled through moments under the Gaussian approximation.
These differences in assumptions reflect the distinct
theoretical approaches employed in the two studies.

\begin{theorem}
\label{theorem1}
\MainTheoremStatement
\end{theorem}

\begin{remark}
The bound of order $\mO(d^4/n^2)$ in Theorem~\ref{theorem1}
provides a theoretical explanation for the faster empirical
convergence observed by \citet{pozza2026skew}, establishing
a second-order convergence rate without logarithmic factors
for all three divergences when the parameter dimension is
fixed. In the proof, we also establish a less sharp bound
of order $\mO(M_n^{12}d^6/n^2)$ using a more general
argument based on uniform control of the local log-density
remainder, without exploiting the specific Gaussian structure
of the symmetric component. This argument can be readily
extended to obtain a sharper error bound for the second
skew-symmetric approximation of \citet{pozza2026skew}
and provides the theoretical foundation for our proposed
family of higher-order approximations with polynomial
corrections of arbitrarily high order in the symmetric
component.
\end{remark}

We generalise the first and second approximations considered
in \citet{pozza2026skew} to a family of skew-symmetric approximations
indexed by a fixed integer $m\geq1$, allowing for arbitrarily high
even-order convergence rates, up to logarithmic factors, under
suitable regularity conditions. Specifically, we first define the
corresponding symmetric approximation as
\begin{equation}
\label{eq:generalized_symmetric_approximation}
\bar q_{n,\widehat{\btheta},(m)}(\btheta)
=
\frac{
\phi_d(\btheta;\widehat{\btheta},\bJ_{\widehat{\btheta}}^{-1})
f_m\left(\sqrt{n}(\btheta-\widehat{\btheta})\right)
}{
\int
\phi_d(\btheta';\widehat{\btheta},\bJ_{\widehat{\btheta}}^{-1})
f_m\left(\sqrt{n}(\btheta'-\widehat{\btheta})\right)
\,d\btheta'
},
\end{equation}
 The resulting generalised
skew-symmetric approximation is given by
\begin{equation*}
q_{n,\widehat{\btheta},(m)}(\btheta)
=
2\bar q_{n,\widehat{\btheta},(m)}(\btheta)
w_{n,\widehat{\btheta}}(\btheta),
\end{equation*}
where $w_{n,\widehat{\btheta}}(\btheta)$ is the skewing function
introduced above, and the polynomial correction term is defined, for $m\geq2$, as
\begin{equation*}
\begin{aligned}
f_m\left(\sqrt{n}(\btheta-\widehat{\btheta})\right)
&=
\sum_{j=0}^{m-1}
\sum_{i=0}^{2\lfloor(m-j)/2\rfloor}
\frac{1}{(2j)!\,i!}
\left(
\sum_{k=2}^{m}
\frac{
\langle n\ba_{\widehat{\btheta}}^{(2k)},
(\btheta-\widehat{\btheta})^{\otimes 2k}\rangle
}{(2k)!}
\right)^i\\
&\quad\times
\left[
\sum_{k=1}^{m-j-1}
\frac{
\langle n\ba_{\widehat{\btheta}}^{(2k+1)},
(\btheta-\widehat{\btheta})^{\otimes(2k+1)}\rangle
}{(2k+1)!}
+
\frac{
\langle\ell_{n,\widehat{\btheta}}^{(2m-2j+1)},
(\btheta-\widehat{\btheta})^{\otimes(2m-2j+1)}\rangle
}{(2m-2j+1)!}
\right]^{2j},
\end{aligned}
\end{equation*}
where $\lfloor\cdot\rfloor$ denotes the floor function and
\begin{equation*}
\ba_{\widehat{\btheta}}^{(k)}
=
\begin{cases}
\displaystyle
\frac{
\ell_{n,\widehat{\btheta}}^{(k)}
+(\log\pi)^{(k)}_{\widehat{\btheta}}
}{n},
&1\leq k\leq2m-1,\\[2ex]
\displaystyle
\frac{\ell_{n,\widehat{\btheta}}^{(k)}}{n},
&2m\leq k\leq2m+1.
\end{cases}
\end{equation*}
Here, empty sums are understood to be zero and zeroth powers
are taken to be one. For $m=1$, we set
$f_1\left(\sqrt{n}(\btheta-\widehat{\btheta})\right)\equiv1$,
so that the symmetric component reduces to the Gaussian
Laplace approximation, whereas $m=2$ recovers the second
skew-symmetric approximation of \citet{pozza2026skew}. Under the reparameterisation $\bh=\sqrt{n}(\btheta-\widehat{\btheta})$,
the density $q_{n,\widehat{\btheta},(m)}(\bh)$ takes the form
\begin{equation}
\label{eq:higher_order_density}
q_{n,\widehat{\btheta},(m)}(\bh)
=
\frac{
2\phi_d(\bh;\boldsymbol{0},\widehat{\bOmega})
f_m(\bh)w_0(\bh)
}{
\mathbb{E}_{\boldsymbol{0},\widehat{\bOmega}}\{f_m(\bh)\}
},
\end{equation}
where $\widehat{\bOmega}^{-1}=\bJ_{\widehat{\btheta}}/n$,
$w_0(\bh)=w_{n,\widehat{\btheta}}(\widehat{\btheta}+\bh/\sqrt{n})$,
$\mathbb{E}_{\boldsymbol{0},\widehat{\bOmega}}\{f_m(\bh)\}
=\int f_m(\bh)
\phi_d(\bh;\boldsymbol{0},\widehat{\bOmega})\,d\bh$,
and
\begin{equation}
\label{eq:higher_order_polynomial}
\begin{aligned}
f_m(\bh)
={}&
\sum_{j=0}^{m-1}
\sum_{i=0}^{2\lfloor(m-j)/2\rfloor}
\frac{1}{(2j)!\,i!}
\left(
\sum_{k=2}^{m}
\frac{
\langle\ba_{\widehat{\btheta}}^{(2k)},\bh^{\otimes 2k}\rangle
}{
(2k)!\,n^{k-1}
}
\right)^i\\
&\quad\times
\left[
\sum_{k=1}^{m-j-1}
\frac{
\langle\ba_{\widehat{\btheta}}^{(2k+1)},\bh^{\otimes(2k+1)}\rangle
}{
(2k+1)!\,n^{(2k-1)/2}
}
+
\frac{
\langle\ell_{n,\widehat{\btheta}}^{(2m-2j+1)}/n,
\bh^{\otimes(2m-2j+1)}\rangle
}{
(2m-2j+1)!\,n^{(2m-2j-1)/2}
}
\right]^{2j}.
\end{aligned}
\end{equation}

The proposed approximation in~\eqref{eq:higher_order_density}
is a valid probability density. Indeed, as shown in the proof
of Theorem~\ref{theorem2}, $f_m(\bh)$ is a strictly positive
polynomial in $\bh$. Since Gaussian distributions admit finite
moments of all orders, the normalising constant satisfies
$0<\mathbb{E}_{\mathbf{0},\widehat{\bOmega}}\{f_m(\bh)\}<\infty$.
The validity of the skew-symmetric approximation then follows
from the symmetry of $f_m(\bh)$ and the identity
$w_0(\bh)+w_0(-\bh)=1$.

We further establish a connection between the symmetric
component in~\eqref{eq:higher_order_density} and the
semi-nonparametric (SNP) densities introduced by
\citet{gallant1987semi}, which are normalised products
of Gaussian densities and squared polynomials. The key
observation is that any nonnegative univariate polynomial
can be expressed as a sum of two squared real polynomials.
In particular, the even-order Taylor polynomial
$\sum_{i=0}^{2k}x^i/i!$ of the exponential function admits
such a representation, since it is strictly positive on
$\mathbb{R}$, as shown in the proof of Theorem~\ref{theorem2}. For each fixed index $j$, the inner
summation over $i$ in \eqref{eq:higher_order_polynomial}
is precisely an even-order Taylor polynomial evaluated at
\[
x = \sum_{k=2}^{m}
\frac{
\langle\ba_{\widehat{\btheta}}^{(2k)},\bh^{\otimes 2k}\rangle
}{
(2k)!\,n^{k-1}
}.
\]
Since this argument is itself a polynomial in $\bh$,
the inner summation can be expressed as a sum of two
squared polynomials in $\bh$. The remaining factor
in the corresponding $j$th term,
\begin{equation*}
\left[
\sum_{k=1}^{m-j-1}
\frac{
\langle\ba_{\widehat{\btheta}}^{(2k+1)},\bh^{\otimes(2k+1)}\rangle
}{
(2k+1)!\,n^{(2k-1)/2}
}
+
\frac{
\langle\ell_{n,\widehat{\btheta}}^{(2m-2j+1)}/n,
\bh^{\otimes(2m-2j+1)}\rangle
}{
(2m-2j+1)!\,n^{(2m-2j-1)/2}
}
\right]^{2j},
\end{equation*}
is itself a squared polynomial. Since the product of a sum
of two squares and another square remains a sum of two squares,
each $j$th term can be expressed as a sum of at most two squared
polynomials. Summing over $j=0,\ldots,m-1$, it follows that
$f_m(\bh)$ admits a representation involving at most $2m$
squared polynomials. Denoting the resulting nonzero polynomials
by $\mathrm{Poly}_v(\bh)$, $v=1,\ldots,V_m$, with $1 \leq V_m\leq2m$, we obtain
\begin{equation*}
f_m(\bh)=\sum_{v=1}^{V_m}\mathrm{Poly}_v(\bh)^2.
\end{equation*}
Hence, the symmetric component of the proposed approximation
can be equivalently expressed as
\begin{align*}
\bar{q}_{n,\widehat{\btheta},(m)}(\bh)
&=
\sum_{v=1}^{V_m}
\frac{
\mathbb{E}_{\boldsymbol{0},\widehat{\bOmega}}\{\mathrm{Poly}_v(\bh)^2\}
}{
\mathbb{E}_{\boldsymbol{0},\widehat{\bOmega}}\{f_m(\bh)\}
}
\frac{
\phi_d(\bh;\boldsymbol{0},\widehat{\bOmega})\mathrm{Poly}_v(\bh)^2
}{
\mathbb{E}_{\boldsymbol{0},\widehat{\bOmega}}\{\mathrm{Poly}_v(\bh)^2\}
}\\
&=
\sum_{v=1}^{V_m}
\underbrace{
\frac{
\mathbb{E}_{\boldsymbol{0},\widehat{\bOmega}}\{\mathrm{Poly}_v(\bh)^2\}
}{
\mathbb{E}_{\boldsymbol{0},\widehat{\bOmega}}\{f_m(\bh)\}
}
}_{\text{mixture weight}}
\underbrace{
\frac{
\left[\mathrm{Poly}_v(\bh)\phi_d(\bh;\boldsymbol{0},2\widehat{\bOmega})\right]^2
}{
\displaystyle\int
\left[\mathrm{Poly}_v(\bh')\phi_d(\bh';\boldsymbol{0},2\widehat{\bOmega})\right]^2
\,d\bh'
}
}_{\text{SNP component density}}.
\end{align*}
This finite-mixture representation establishes a connection
between our higher-order symmetric approximations and
classical SNP densities. In particular, the cases $m=1$
and $m=2$ recover the first and second skew-symmetric
approximations of \citet{pozza2026skew}, respectively,
while $m\geq3$ yields further refinements through
higher-order polynomial corrections to the symmetric
component. To establish error bounds for this general
family, we replace Assumption~\ref{ass:bound} with the
following assumption, which imposes uniform bounds on
higher-order derivatives of the log-likelihood and log-prior.

\begin{assumption}
\label{ass:bound1}
Fix an integer $m\geq1$. For some constants
$0<\bar{\eta}_1<\bar{\eta}_2<\infty$, the event
$\widetilde{A}_{n,0}
=\{\lambda_{\min}(\bJ_{\widehat{\btheta}}/n)>\bar{\eta}_1\}
\cap\{\lambda_{\max}(\bJ_{\widehat{\btheta}}/n)<\bar{\eta}_2\}$
satisfies $P_0^n(\widetilde{A}_{n,0})=1-o(1)$.
Moreover, for some constants $\delta,L>0$, with
$P_0^n$-probability tending to one, $\ell_n$ and $\log\pi$
are $(2m+2)$-times and $2m$-times continuously differentiable,
respectively, on
$B_\delta(\widehat{\btheta})
=\{\btheta\in\Theta:\|\btheta-\widehat{\btheta}\|<\delta\}$,
and the bounds
$\|\ell_n^{(k)}(\btheta)/n\|\leq L$ for $k=3,\ldots,2m+2$
and $\|(\log\pi)^{(k)}(\btheta)\|\leq L$ for $k=2,\ldots,2m$
hold uniformly over $B_\delta(\widehat{\btheta})$,
where $\|\cdot\|$ denotes the Euclidean norm for vectors
and the spectral norm for derivative tensors.
\end{assumption}

\begin{theorem}
    \label{theorem2}
    \MainTheoremStatementt
\end{theorem}

\begin{remark}
Theorem~\ref{theorem2} extends Theorem~\ref{theorem1}
to the proposed family of higher-order skew-symmetric
approximations, establishing an error bound of order
$\mO(n^{-2m}(\log n)^{6m})$ for fixed $d$ and $m$.
The case $m=1$ recovers the alternative bound in
Theorem~\ref{theorem1}, whereas $m=2$ establishes a
fourth-order convergence rate, up to logarithmic factors,
for the second skew-symmetric approximation of
\citet{pozza2026skew}.
More generally, by imposing higher-order smoothness
conditions on the log-likelihood and log-prior,
the proposed construction achieves arbitrarily high
even-order convergence rates for the $\mathrm{KL}$,
reverse-$\mathrm{KL}$ and $\alpha$-divergences.
When $d$ increases with $n$, the error bound takes the
form $\mO((M_n^6d^3/n)^{2m})$, which vanishes under the
dimensional growth condition $d=o(n^{1/3}/\log n)$,
consistent with the regime considered by \citet{pozza2026skew}.
Thus, successive polynomial refinements of the symmetric
component yield progressively faster convergence rates
without imposing a more restrictive dimensional growth
condition.
\end{remark}

\section{Discussion}

In this note, we have developed a unified theoretical
framework for establishing sharper divergence bounds for
the skew-symmetric posterior approximations of
\citet{pozza2026skew}. For their skewness-corrected Laplace approximate posterior,
our variance-based approach yields a bound of order
$\mO(d^4/n^2)$ for the KL, reverse-KL and $\alpha$-divergences,
providing a theoretical explanation for their empirical
findings. More broadly, our framework provides a general
template for establishing divergence bounds based on
posterior and approximation contraction bounds, appropriate
tail moment bounds, and uniform control of the local
log-density remainder. Its applicability beyond Gaussian
symmetric components enables us to sharpen the error
bounds for their second approximation and construct a
family of higher-order approximations. By systematically
refining the polynomial correction in the symmetric
component while retaining the original skewing function,
the proposed family achieves arbitrarily high even-order
convergence rates, up to logarithmic factors, without
imposing a more restrictive dimensional growth condition. An interesting direction for future research is to extend
the variance-based analysis to higher-order approximations,
with the aim of sharpening the dimensional dependence
and eliminating logarithmic factors. From a computational
perspective, the finite-mixture representation of the
symmetric components in terms of SNP densities may
facilitate the development of efficient sampling algorithms.
Determining an appropriate approximation order $m$ in
finite-sample settings also warrants further investigation.

\bibliographystyle{agsm}
\bibliography{paper-ref}

\newpage
\appendix

\section{Proofs of Theorems}

\begin{theorem}
    \MainTheoremStatement
\end{theorem}

\begin{proof}
\noindent\textbf{Proof for the KL and reverse-KL divergences.}
By Theorem~1 of \citet{pozza2026skew}, the symmetrized KL divergence can be expressed as

\begin{align}
&\KL\left[\pi_n(\bh)\Vert q_{n,\widehat\btheta,(1)}(\bh)\right]
+\KL\left[q_{n,\widehat\btheta,(1)}(\bh)\Vert\pi_n(\bh)\right]
=
\KL\left[\bar\pi_{n,\widehat\btheta}(\bh)\Vert
\bar q_{n,\widehat\btheta,(1)}(\bh)\right]
+\KL\left[\bar q_{n,\widehat\btheta,(1)}(\bh)
\Vert\bar\pi_{n,\widehat\btheta}(\bh)\right],\nonumber
\\
&=
\iint
\log\left(
\frac{\bar\pi_{n,\widehat\btheta}(\bh)}
{\bar q_{n,\widehat\btheta,(1)}(\bh)}
\right)
\bar\pi_{n,\widehat\btheta}(\bh)
\bar q_{n,\widehat\btheta,(1)}(\bh')
\,d\bh\,d\bh' +
\iint
\log\left(
\frac{\bar q_{n,\btheta,(1)}(\bh')}
{\bar\pi_n(\bh')}
\right)
\bar q_{n,\widehat\btheta,(1)}(\bh')
\bar\pi_{n,\widehat\btheta}(\bh)
\,d\bh'\,d\bh, \nonumber
\\
&=
\iint
\log\left(
\frac{\bar\pi_{n,\widehat\btheta}(\bh)}
{\bar q_{n,\widehat\btheta,(1)}(\bh)}
\frac{\bar q_{n,\widehat\btheta,(1)}(\bh')}
{\bar\pi_{n,\widehat\btheta}(\bh')}
\right)
\bar\pi_{n,\widehat\btheta}(\bh)
\bar q_{n,\widehat\btheta,(1)}(\bh')
\,d\bh\,d\bh'.
\label{eq:integral}
\end{align}
Let $P_{\bar{q}_{n,\widehat\btheta,(1)}}(\widetilde{\bK}_n)$
and $\bar\Pi_n(\widetilde{\bK}_n)$ denote the normalizing
constants of $\bar q_{n,\widehat\btheta,(1)}^{\widetilde{\bK}_n}$
and $\bar\pi_{n,\widehat\btheta}^{\widetilde{\bK}_n}$,
respectively. The domain of integration in~\eqref{eq:integral}
can be partitioned into $\widetilde{\bK}_n\times\widetilde{\bK}_n$
and its complement. By Lemma~D.4 of \citet{durante2024skewed},
Lemma~B.1 of \citet{pozza2026skew}, Proposition~6 of
\citet{wang2004skew}, and the arguments used to establish
the total variation bound in \citet{pozza2026skew}, we have
\[
P_{\bar{q}_{n,\widehat\btheta,(1)}}(\widetilde{\bK}_n^c)
=\mo(n^{-2}),
\qquad
\bar\Pi_n(\widetilde{\bK}_n^c)=\mo(n^{-2}),
\]
for sufficiently large $c_0$. These contraction bounds, together with
Lemma~\ref{lemma: posterior tail moment bound} and
arguments analogous to those of \citet{pozza2026skew},
ensure that the contribution to~\eqref{eq:integral}
from outside $\widetilde{\bK}_n\times\widetilde{\bK}_n$
is of order $\mo(n^{-2})$ and hence asymptotically
negligible. It thus suffices to control the integral over
$\widetilde{\bK}_n\times\widetilde{\bK}_n$. Then we obtain
\begin{align}
    &\iint_{\widetilde{\bK}_n \times \widetilde{\bK}_n}
\log\left(
\frac{\bar\pi_{n,\widehat\btheta}(\bh)}
{\bar q_{n,\widehat\btheta,(1)}(\bh)}
\frac{\bar q_{n,\widehat\btheta,(1)}(\bh')}
{\bar\pi_{n,\widehat\btheta}(\bh')}
\right)
\bar\pi_{n,\widehat\btheta}(\bh)
\bar q_{n,\widehat\btheta,(1)}(\bh')
\,d\bh\,d\bh',\nonumber\\  &=  \iint_{\widetilde{\bK}_n \times \widetilde{\bK}_n}
\log\left(
\frac{\bar\pi^{\widetilde{\bK}_n}_{n,\widehat\btheta}(\bh)}
{\bar q^{\widetilde{\bK}_n}_{n,\widehat\btheta,(1)}(\bh)}
\frac{\bar q^{\widetilde{\bK}_n}_{n,\widehat\btheta,(1)}(\bh')}
{\bar\pi^{\widetilde{\bK}_n}_{n,\widehat\btheta}(\bh')}
\right)
\bar\pi^{\widetilde{\bK}_n}_{n,\widehat\btheta}(\bh)
\bar q^{\widetilde{\bK}_n}_{n,\widehat\btheta,(1)}(\bh')P_{\bar{q}_{n,\widehat\btheta,(1)}}(\widetilde{\bK}_n)\bar\Pi_n(\widetilde{\bK}_n)
\,d\bh\,d\bh',\nonumber\\
&= P_{\bar{q}_{n,\widehat\btheta,(1)}}(\widetilde{\bK}_n)\bar\Pi_n(\widetilde{\bK}_n)
\left\{
\KL\!\left(\bar\pi^{\widetilde{\bK}_n}_{n,\widehat\btheta}(\bh)
\Vert \bar q^{\widetilde{\bK}_n}_{n,\widehat\btheta,(1)}(\bh)\right)
+
\KL\!\left(\bar q^{\widetilde{\bK}_n}_{n,\widehat\btheta,(1)}(\bh')
\Vert \bar\pi^{\widetilde{\bK}_n}_{n,\widehat\btheta}(\bh')\right)
\right\},
\label{eq:conintegral}
\end{align}
where
\begin{equation}
P_{\bar{q}_{n,\widehat\btheta,(1)}}(\widetilde{\bK}_n)
\bar\Pi_n(\widetilde{\bK}_n)
=
1+\mo(n^{-2}).
\label{eq:constant_part}
\end{equation}
For the KL terms in~\eqref{eq:conintegral}, we focus on the KL divergence, as the argument for the reverse-KL divergence is analogous. We first reformulate Lemma~B.2 of \citet{pozza2026skew}. Let
$\tilde{\ell}_n(\btheta)=\log\{\pi(\btheta)L_n(\btheta)\}$ denote the unnormalized log-posterior. Then,
\begin{equation}
\tilde r_{n,1}(\bh)
:=\\
\log\left[
\left\{
\exp\left(\tilde\ell_n(\widehat\btheta+\bh/\sqrt n)-\tilde\ell_n(\widehat\btheta)\right)
+
\exp\left(\tilde\ell_n(\widehat\btheta-\bh/\sqrt n)-\tilde\ell_n(\widehat\btheta)\right)
\right\}/2
\right]
+
\bh^{\mathsf T}\widehat\bOmega^{-1}\bh/2,
\label{eq:r_n}
\end{equation}
where,
\begin{equation}
    \sup_{\bh\in\widetilde{\bK}_n}
|\tilde r_{n,1}(\bh)|
=
\mO(M_n^{6}d^3/n).
\label{eq:r_n_bound}
\end{equation}
For subsequent arguments, we rewrite~\eqref{eq:r_n} as
\begin{equation}
\tilde r_{n,1}(\bh)
=
\log\left\{
\bar\pi_{n,\widehat\btheta}(\bh)/
\bar\pi_{n,\widehat\btheta}(\mathbf{0})
\right\}
-
\log\left\{
\bar q_{n,\widehat\btheta,(1)}(\bh)/
\bar q_{n,\widehat\btheta,(1)}(\mathbf{0})
\right\}.
\label{eq:reformu_r_n}
\end{equation}
Thus, from~\eqref{eq:reformu_r_n}, the symmetrized posterior density of $\bh$ can be expressed as
\begin{equation}
\bar\pi_{n,\widehat\btheta}(\bh)
=
\bar\pi_{n,\widehat\btheta}(\mathbf{0})
\frac{\bar q_{n,\widehat\btheta,(1)}(\bh)}
{\bar q_{n,\widehat\btheta,(1)}(\mathbf{0})}
\exp\{\tilde r_{n,1}(\bh)\}.
\label{eq:Express_symmetryposter}
\end{equation}
Consequently, $\bar\Pi_n(\widetilde{\bK}_n)$ can be written as
\begin{align}
\bar\Pi_n(\widetilde{\bK}_n)
&=
\int_{\widetilde{\bK}_n}
\bar\pi_{n,\widehat\btheta}(\bh)\,d\bh,
\nonumber\\
&=
\frac{\bar\pi_{n,\widehat\btheta}(\mathbf{0})}
{\bar q_{n,\widehat\btheta,(1)}(\mathbf{0})}
\int_{\widetilde{\bK}_n}
\bar q_{n,\widehat\btheta,(1)}(\bh)
\exp\{\tilde r_{n,1}(\bh)\}\,d\bh,
\nonumber\\
&=
\frac{\bar\pi_{n,\widehat\btheta}(\mathbf{0})}
{\bar q_{n,\widehat\btheta,(1)}(\mathbf{0})}
P_{q_{n,\widehat\btheta,(1)}}(\widetilde{\bK}_n)
\int_{\widetilde{\bK}_n}
\bar q^{\widetilde{\bK}_n}_{n,\widehat\btheta,(1)}(\bh)
\exp\{\tilde r_{n,1}(\bh)\}\,d\bh,
\nonumber\\
&=
\frac{\bar\pi_{n,\widehat\btheta}(\mathbf{0})}
{\bar q_{n,\widehat\btheta,(1)}(\mathbf{0})}
P_{q_{n,\widehat\btheta,(1)}}(\widetilde{\bK}_n)
\mathbb E_{\bar q^{\widetilde{\bK}_n}_{n,\widehat\btheta,(1)}}
\left[\exp\{\tilde r_{n,1}(\bH)\}\right],
\label{eq:con_normalization}
\end{align}
where $\bH\sim\bar q^{\widetilde{\bK}_n}_{n,\widehat\btheta,(1)}$. For $\bh\in\widetilde{\bK}_n$, combining~\eqref{eq:Express_symmetryposter} and~\eqref{eq:con_normalization} yields
\begin{align}
\frac{\bar q^{\widetilde{\bK}_n}_{n,\widehat\btheta,(1)}(\bh)}
{\bar\pi^{\widetilde{\bK}_n}_{n,\widehat\btheta}(\bh)}
&=
\frac{\bar q_{n,\widehat\btheta,(1)}(\bh)}
{P_{q_{n,\widehat\btheta,(1)}}(\widetilde{\bK}_n)}
\cdot
\frac{\bar\Pi_n(\widetilde{\bK}_n)}
{\bar\pi_{n,\widehat\btheta}(\bh)},\nonumber
\\
&=
\frac{\bar q_{n,\widehat\btheta,(1)}(\bh)}
{P_{q_{n,\widehat\btheta,(1)}}(\widetilde{\bK}_n)}
\cdot
\frac{P_{q_{n,\widehat\btheta,(1)}}(\widetilde{\bK}_n)}
{\bar q_{n,\widehat\btheta,(1)}(\bh)}
\frac{
\mathbb E_{\bar q^{\widetilde{\bK}_n}_{n,\widehat\btheta,(1)}}
\left[\exp\{\tilde r_{n,1}(\bH)\}\right]
}{
\exp\{\tilde r_{n,1}(\bh)\}
},\nonumber
\\
&=
\frac{
\mathbb E_{\bar q^{\widetilde{\bK}_n}_{n,\widehat\btheta,(1)}}
\left[\exp\{\tilde r_{n,1}(\bH)\}\right]
}{
\exp\{\tilde r_{n,1}(\bh)\}
}.
\label{eq:truncated_density}
\end{align}
Moreover, since $\bH\in\widetilde{\bK}_n$ almost surely under $\bar q^{\widetilde{\bK}_n}_{n,\widehat\btheta,(1)}$, we have
\begin{equation}
\label{eq:uniform_H}
    \frac{\bar q^{\widetilde{\bK}_n}_{n,\widehat\btheta,(1)}(\bH)}
{\bar\pi^{\widetilde{\bK}_n}_{n,\widehat\btheta}(\bH)}
=
\frac{
\mathbb E_{\bar q^{\widetilde{\bK}_n}_{n,\widehat\btheta,(1)}}
\left[\exp\{\tilde r_{n,1}(\bH)\}\right]
}{
\exp\{\tilde r_{n,1}(\bH)\}
}
\end{equation}
almost surely under $\bar q^{\widetilde{\bK}_n}_{n,\widehat\btheta,(1)}$. Hence, the KL divergence in~\eqref{eq:conintegral} satisfies
\begin{align}
\KL\!\left(
\bar q^{\widetilde{\bK}_n}_{n,\widehat\btheta,(1)}
\Vert
\bar\pi^{\widetilde{\bK}_n}_{n,\widehat\btheta}
\right)
&=
\mathbb E_{\bar q^{\widetilde{\bK}_n}_{n,\widehat\btheta,(1)}}
\left[
\log
\frac{\bar q^{\widetilde{\bK}_n}_{n,\widehat\btheta,(1)}(\bH)}
{\bar\pi^{\widetilde{\bK}_n}_{n,\widehat\btheta}(\bH)}
\right],
\nonumber\\
&=
\log
\mathbb E_{\bar q^{\widetilde{\bK}_n}_{n,\widehat\btheta,(1)}}
\left[\exp\{\tilde r_{n,1}(\bH)\}\right]
-
\mathbb E_{\bar q^{\widetilde{\bK}_n}_{n,\widehat\btheta,(1)}}
\left[\tilde r_{n,1}(\bH)\right],
\label{eq:hoeffing}
\end{align}
where the second equality follows from~\eqref{eq:uniform_H}. Then
since
\begin{equation}
\label{eq:uniform_bound}
    \inf_{\bh\in\widetilde{\bK}_n}\tilde r_{n,1}(\bh)
\leq
\tilde r_{n,1}(\bH)
\leq
\sup_{\bh\in\widetilde{\bK}_n}\tilde r_{n,1}(\bh)
\end{equation}
almost surely under $\bar q^{\widetilde{\bK}_n}_{n,\widehat\btheta,(1)}$ by Assumptions~\ref{ass:prior_bound} and~\ref{ass:bound}, applying Hoeffding's lemma to~\eqref{eq:hoeffing} and using~\eqref{eq:r_n_bound} yields
\begin{align}
\KL\!\left(
\bar q^{\widetilde{\bK}_n}_{n,\widehat\btheta,(1)}
\Vert
\bar\pi^{\widetilde{\bK}_n}_{n,\widehat\btheta}
\right)
&\leq
\frac{1}{8}
\left\{
\sup_{\bh\in\widetilde{\bK}_n}\tilde r_{n,1}(\bh)
-
\inf_{\bh\in\widetilde{\bK}_n}\tilde r_{n,1}(\bh)
\right\}^2,
\nonumber\\
&\leq
\frac{1}{2}
\sup_{\bh\in\widetilde{\bK}_n}
|\tilde r_{n,1}(\bh)|^2,
\nonumber\\
&=
\mO(M_n^{12}d^6/n^2).
\label{eq:bound_reKL}
\end{align}
An analogous argument gives the same bound for the reverse-KL divergence. Combining~\eqref{eq:constant_part} and~\eqref{eq:bound_reKL}, we obtain
\[
\KL\!\left(\pi_n\Vert q_{n,\widehat\btheta,(1)}\right)
+
\KL\!\left(q_{n,\widehat\btheta,(1)}\Vert\pi_n\right)
=
\mO\left(\frac{M_n^{12}d^6}{n^2}\right).
\]

\noindent\textbf{Proof for the $\alpha$-divergences with $\alpha \in (0,1)$.}
Following an argument similar to that of \citet{pozza2026skew}, we obtain
\begin{equation}
\label{eq:alpha_divergence_K_c}
    \int_{\widetilde{\bK}_n^c}
    \bar{\pi}_{n,\hat{\btheta}}^\alpha(\bh)
    \left\{\bar{q}_{n,\hat{\btheta},(1)}(\bh)\right\}^{1-\alpha}
    \,d\bh \leq
    \left\{
    \int_{\widetilde{\bK}_n^c}
    \bar{\pi}_{n,\hat{\btheta}}\bh)\,d\bh
    \right\}^{\alpha}
    \left\{
    \int_{\widetilde{\bK}_n^c}
    \bar{q}_{n,\hat{\btheta},(1)}(\bh)\,d\bh
    \right\}^{1-\alpha}
    =
    \mO(n^{-2}).
\end{equation}
We next consider the integral over $\widetilde{\bK}_n$. By the definitions of the normalized truncated densities,
\begin{align*}
    &\int_{\widetilde{\bK}_n}
    \bar{\pi}_{n,\widehat\btheta}^{\alpha}(\bh)
    \left\{\bar{q}_{n,\widehat\btheta,(1)}(\bh)\right\}^{1-\alpha}
    \,d\bh \\
    &\quad=
    \left\{\bar\Pi_n(\widetilde{\bK}_n)\right\}^{\alpha}
    \left\{P_{\bar{q}_{n,\widehat\btheta,(1)}}(\widetilde{\bK}_n)\right\}^{1-\alpha}
    \int_{\widetilde{\bK}_n}
    \left\{
    \frac{\bar\pi_{n,\widehat\btheta}^{\widetilde{\bK}_n}(\bh)}
    {\bar q_{n,\widehat\btheta,(1)}^{\widetilde{\bK}_n}(\bh)}
    \right\}^{\alpha}
    \bar q_{n,\widehat\btheta,(1)}^{\widetilde{\bK}_n}(\bh)
    \,d\bh.
\end{align*}
Using~\eqref{eq:uniform_H} and the density ratio representation in~\eqref{eq:truncated_density}, we obtain
\begin{align}
    &\int_{\widetilde{\bK}_n}
    \bar{\pi}_{n,\widehat\btheta}^{\alpha}(\bh)
    \left\{\bar{q}_{n,\widehat\btheta,(1)}(\bh)\right\}^{1-\alpha}
    \,d\bh \notag\\
    &\quad=
    \left\{1+\mo(n^{-2})\right\}
    \frac{
    \mathbb E_{\bar q_{n,\widehat\btheta,(1)}^{\widetilde{\bK}_n}}
    \left[\exp\{\alpha\tilde r_{n,1}(\bH)\}\right]
    }{
    \left\{
    \mathbb E_{\bar q_{n,\widehat\btheta,(1)}^{\widetilde{\bK}_n}}
    \left[\exp\{\tilde r_{n,1}(\bH)\}\right]
    \right\}^{\alpha}
    }.
    \label{eq:alpha_divergence_inside}
\end{align}
For the numerator in~\eqref{eq:alpha_divergence_inside}, consider the function $f(x)=\exp(\alpha x)$, which is strictly convex since $f''(x)=\alpha^2\exp(\alpha x)>0$ for $\alpha\in(0,1)$. Moreover, $\tilde r_{n,1}(\bH)$ is almost surely bounded under $\bar q_{n,\widehat\btheta,(1)}^{\widetilde{\bK}_n}$ by~\eqref{eq:uniform_bound}. Thus, Jensen's inequality yields
\begin{equation}
    \label{eq:nominator}
    \mathbb E_{\bar q_{n,\widehat\btheta,(1)}^{\widetilde{\bK}_n}}
    \left[\exp\{\alpha\tilde r_{n,1}(\bH)\}\right]
    \geq
    \exp\left\{
    \alpha\mathbb E_{\bar q_{n,\widehat\btheta,(1)}^{\widetilde{\bK}_n}}
    \left[\tilde r_{n,1}(\bH)\right]
    \right\}.
\end{equation}
For the denominator in~\eqref{eq:alpha_divergence_inside}, applying~\eqref{eq:hoeffing} together with~\eqref{eq:bound_reKL} yields
\begin{align}
    \log
    \mathbb E_{\bar q^{\widetilde{\bK}_n}_{n,\widehat\btheta,(1)}}
    \left[\exp\{\tilde r_{n,1}(\bH)\}\right]
    -
    \mathbb E_{\bar q^{\widetilde{\bK}_n}_{n,\widehat\btheta,(1)}}
    \left[\tilde r_{n,1}(\bH)\right]
    &\leq
    \frac{1}{2}
    \sup_{\bh\in\widetilde{\bK}_n}
    |\tilde r_{n,1}(\bh)|^2,
    \nonumber\\
    \log
    \mathbb E_{\bar q^{\widetilde{\bK}_n}_{n,\widehat\btheta,(1)}}
    \left[\exp\{\tilde r_{n,1}(\bH)\}\right]
    &\leq
    \mathbb E_{\bar q^{\widetilde{\bK}_n}_{n,\widehat\btheta,(1)}}
    \left[\tilde r_{n,1}(\bH)\right]
    +
    \frac{1}{2}
    \sup_{\bh\in\widetilde{\bK}_n}
    |\tilde r_{n,1}(\bh)|^2,
    \nonumber\\
    \mathbb E_{\bar q^{\widetilde{\bK}_n}_{n,\widehat\btheta,(1)}}
    \left[\exp\{\tilde r_{n,1}(\bH)\}\right]
    &\leq
    \exp\left\{
    \mathbb E_{\bar q^{\widetilde{\bK}_n}_{n,\widehat\btheta,(1)}}
    \left[\tilde r_{n,1}(\bH)\right]
    +
    \frac{1}{2}
    \sup_{\bh\in\widetilde{\bK}_n}
    |\tilde r_{n,1}(\bh)|^2
    \right\},
    \nonumber\\
    \left\{
    \mathbb E_{\bar q^{\widetilde{\bK}_n}_{n,\widehat\btheta,(1)}}
    \left[\exp\{\tilde r_{n,1}(\bH)\}\right]
    \right\}^{\alpha}
    &\leq
    \exp\left\{
    \alpha
    \mathbb E_{\bar q^{\widetilde{\bK}_n}_{n,\widehat\btheta,(1)}}
    \left[\tilde r_{n,1}(\bH)\right]
    +
    \frac{\alpha}{2}
    \sup_{\bh\in\widetilde{\bK}_n}
    |\tilde r_{n,1}(\bh)|^2
    \right\}.
    \label{eq:denominator}
\end{align}
Combining~\eqref{eq:nominator} and \eqref{eq:denominator} into~\eqref{eq:alpha_divergence_inside}, we have
\begin{equation}
        \frac{
    \mathbb E_{\bar q_{n,\widehat\btheta,(1)}^{\widetilde{\bK}_n}}
    \left[\exp\{\alpha\tilde r_{n,1}(\bH)\}\right]
    }{
    \left\{
    \mathbb E_{\bar q_{n,\widehat\btheta,(1)}^{\widetilde{\bK}_n}}
    \left[\exp\{\tilde r_{n,1}(\bH)\}\right]
    \right\}^{\alpha}
    } \geq \frac{    \exp\left\{
    \alpha\mathbb E_{\bar q_{n,\widehat\btheta,(1)}^{\widetilde{\bK}_n}}
    \left[\tilde r_{n,1}(\bH)\right]
    \right\}}{    \exp\left\{
    \alpha
    \mathbb E_{\bar q^{\widetilde{\bK}_n}_{n,\widehat\btheta,(1)}}
    \left[\tilde r_{n,1}(\bH)\right]
    +
    \frac{\alpha}{2}
    \sup_{\bh\in\widetilde{\bK}_n}
    |\tilde r_{n,1}(\bh)|^2
    \right\}} = \exp{\{-\frac{\alpha}{2} \sup_{\bh\in\widetilde{\bK}_n}
    |\tilde r_{n,1}(\bh)|^2 \}}.
    \label{eq:sharper_inside}
\end{equation}
Thus, letting $\mathcal{D}_{\alpha}$ denote the $\alpha$-divergence, we combine~\eqref{eq:alpha_divergence_K_c}, \eqref{eq:alpha_divergence_inside}, and~\eqref{eq:sharper_inside} to obtain
\begin{align*}
    \mathcal{D}_{\alpha}
    \left[
    \pi_n(\bh)
    \Vert
    q_{n,\widehat{\btheta},(1)}(\bh)
    \right]
    &=
    \mathcal{D}_{\alpha}
    \left[
    \bar{\pi}_{n,\widehat{\btheta}}(\bh)
    \Vert
    \bar{q}_{n,\widehat{\btheta},(1)}(\bh)
    \right]\\
    &=
    \frac{1}{\alpha(1-\alpha)}
    \biggl\{
    1-
    \int_{\widetilde{\bK}_n}
    \bar{\pi}_{n,\widehat\btheta}^{\alpha}(\bh)
    \left\{\bar{q}_{n,\widehat\btheta,(1)}(\bh)\right\}^{1-\alpha}
    \,d\bh\\
    &\qquad\qquad-
    \int_{\widetilde{\bK}_n^c}
    \bar{\pi}_{n,\widehat\btheta}^{\alpha}(\bh)
    \left\{\tilde q_{n,\widehat\btheta,(1)}(\bh)\right\}^{1-\alpha}
    \,d\bh
    \biggr\}\\
    &\leq
    \frac{1}{\alpha(1-\alpha)}
    \left[
    1-
    \left\{1+\mo(n^{-2})\right\}
    \exp\left\{
    -\frac{\alpha}{2}
    \sup_{\bh\in\widetilde{\bK}_n}
    |\tilde r_{n,1}(\bh)|^2
    \right\} +\mO(n^{-2})
    \right]\\
    &=
    \frac{1}{\alpha(1-\alpha)}
    \left[
    1-
    \exp\left\{
    -\frac{\alpha}{2}
    \sup_{\bh\in\widetilde{\bK}_n}
    |\tilde r_{n,1}(\bh)|^2
    \right\}
    +\mO(n^{-2})
    \right]\\
    &\leq
    \frac{1}{\alpha(1-\alpha)}
    \left\{
    \frac{\alpha}{2}
    \sup_{\bh\in\widetilde{\bK}_n}
    |\tilde r_{n,1}(\bh)|^2
    +\mO(n^{-2})
    \right\}\\
    &=
    \mO\left(
    \frac{M_n^{12}d^6}{n^2}
    \right),
\end{align*}
where the second inequality follows from $1-e^{-x}\leq x$, and the final rate follows from~\eqref{eq:r_n_bound}. This completes the proof.

\noindent\textbf{Proof of sharper bounds for the KL, reverse KL and $\alpha$-divergences.}
 Let
\[
\Delta_{r,1}
=
\sup_{\bh\in\widetilde{\bK}_n}\tilde{r}_{n,1}(\bh)
-
\inf_{\bh\in\widetilde{\bK}_n}\tilde{r}_{n,1}(\bh).
\]
By Lemma~\ref{lem:general variance-based divergence}, we have
\begin{align}
\mathcal{D}\!\left(
\bar q^{\widetilde{\bK}_n}_{n,\widehat\btheta,(1)}
\Vert
\bar\pi^{\widetilde{\bK}_n}_{n,\widehat\btheta}
\right)
&\leq
\frac{1}{2}e^{\Delta_{r,1}}
\operatorname{Var}_{\bar q^{\widetilde{\bK}_n}_{n,\widehat\btheta,(1)}}
\{\tilde{r}_{n,1}(\bH)\}
\nonumber\\
&\leq
\frac{1}{2}e^{\Delta_{r,1}}
\mathbb{E}_{\bar q^{\widetilde{\bK}_n}_{n,\widehat\btheta,(1)}}
[\tilde{r}_{n,1}(\bH)^2].
\label{eq:KL_sharper_bound}
\end{align}
Unlike the preceding proofs, which rely on Hoeffding's
lemma in~\eqref{eq:hoeffing}, we employ
Lemma~\ref{lem:general variance-based divergence}
to control the divergence between the distributions
restricted to $\widetilde{\bK}_n$. The key idea is to
bound the second derivative of the cumulant generating
function of $\tilde{r}_{n,1}(\bH)$ under
$\bar q^{\widetilde{\bK}_n}_{n,\widehat\btheta,(1)}$,
thereby controlling the divergence through the variance
of the remainder rather than solely through its range.

Starting from~\eqref{eq:r_n}, under Assumption~\ref{ass:bound}, we have
\begin{align*}
\ell_n\left(\hat{\btheta}+\frac{\bh}{\sqrt n}\right)
-\ell_n(\hat{\btheta})
&=
\frac{\langle\ell_{n,\hat{\btheta}}^{(1)},\bh\rangle}{\sqrt n}
+\frac{\langle\ell_{n,\hat{\btheta}}^{(2)},\bh^{\otimes2}\rangle}{2n}
+\frac{\langle\ell_{n,\hat{\btheta}}^{(3)},\bh^{\otimes3}\rangle}{6n^{3/2}}
+\mO\left(\frac{\|\bh\|^4}{n}\right),\\
\ell_n\left(\hat{\btheta}-\frac{\bh}{\sqrt n}\right)
-\ell_n(\hat{\btheta})
&=
-\frac{\langle\ell_{n,\hat{\btheta}}^{(1)},\bh\rangle}{\sqrt n}
+\frac{\langle\ell_{n,\hat{\btheta}}^{(2)},\bh^{\otimes2}\rangle}{2n}
-\frac{\langle\ell_{n,\hat{\btheta}}^{(3)},\bh^{\otimes3}\rangle}{6n^{3/2}}
+\mO\left(\frac{\|\bh\|^4}{n}\right),\\
\log\pi\left(\hat{\btheta}+\frac{\bh}{\sqrt n}\right)
-\log\pi(\hat{\btheta})
&=
\frac{\langle(\log\pi)_{\hat{\btheta}}^{(1)},\bh\rangle}{\sqrt n}
+\frac{\langle(\log\pi)_{\hat{\btheta}}^{(2)},\bh^{\otimes2}\rangle}{2n}
+\mO\left(\frac{\|\bh\|^2}{n}\right),\\
\log\pi\left(\hat{\btheta}-\frac{\bh}{\sqrt n}\right)
-\log\pi(\hat{\btheta})
&\textbf{}=
-\frac{\langle(\log\pi)_{\hat{\btheta}}^{(1)},\bh\rangle}{\sqrt n}
+\frac{\langle(\log\pi)_{\hat{\btheta}}^{(2)},\bh^{\otimes2}\rangle}{2n}
+\mO\left(\frac{\|\bh\|^2}{n}\right).
\end{align*}
Since
$\ell_{n,\hat{\btheta}}^{(1)}
+(\log\pi)_{\hat{\btheta}}^{(1)}=\mathbf{0}$
and
$\ell_{n,\hat{\btheta}}^{(2)}
+(\log\pi)_{\hat{\btheta}}^{(2)}=-\bJ_{\hat{\btheta}}$,
combining the preceding Taylor expansions yields
\begin{equation}
\tilde{r}_{n,1}(\bh)
=
\log\left[
\frac{1}{2}\exp\left\{
\frac{\langle\ell_{n,\hat{\btheta}}^{(3)},\bh^{\otimes3}\rangle}{6n^{3/2}}
+\mO\left(\frac{\|\bh\|^4+\|\bh\|^2}{n}\right)
\right\}
+\frac{1}{2}\exp\left\{
-\frac{\langle\ell_{n,\hat{\btheta}}^{(3)},\bh^{\otimes3}\rangle}{6n^{3/2}}
+\mO\left(\frac{\|\bh\|^4+\|\bh\|^2}{n}\right)
\right\}
\right].
\end{equation}
Since $0\leq\log\cosh(x)\leq x^2/2$ for $x\in\mathbb R$,
we further obtain
\begin{equation}
\label{eq:r_n1.sharper}
|\tilde{r}_{n,1}(\bh)|
\leq
\frac{1}{72n}
\langle\frac{\ell_{n,\hat{\btheta}}^{(3)}}{n},\bh^{\otimes3}\rangle^2
+\mO\left(\frac{\|\bh\|^4+\|\bh\|^2}{n}\right).
\end{equation}
The key to obtaining a sharper bound is to retain the
contraction involving the third-order derivative tensor,
rather than immediately applying the spectral norm bound
in Assumption~\ref{ass:bound}. Using the inequality $(x+y+z)^2\leq3(x^2+y^2+z^2)$,
we obtain
\begin{equation}
\label{eq:r_n1_square}
\mathbb{E}_{\bar q_{n,\hat{\btheta},(1)}^{\tilde{\bK}_n}}
[\tilde{r}_{n,1}(\bH)^2]\leq
\frac{C_4}{n^2}
\mathbb{E}_{\bar q_{n,\hat{\btheta},(1)}^{\tilde{\bK}_n}}
\left[
\left\langle
\ell_{n,\hat{\btheta}}^{(3)}/n,\bH^{\otimes3}
\right\rangle^4
+\|\bH\|^8+\|\bH\|^4
\right],
\end{equation}
for some positive constant $C_4$ independent of $n$ and $d$. On the event $\widetilde{A}_{n,5}$, the eigenvalue condition
required by Lemma~\ref{lemma:truncate_to_untruncate} holds.
Applying this lemma, we obtain
\begin{align}
&\mathbb{E}_{\bar q_{n,\hat{\btheta},(1)}^{\tilde{\bK}_n}}
\left[
\left\langle
\ell_{n,\hat{\btheta}}^{(3)}/n,\bH^{\otimes3}
\right\rangle^4
+\|\bH\|^8+\|\bH\|^4
\right]\nonumber\\
&\quad\leq
(1+a_n)
\mathbb{E}_{\bar q_{n,\hat{\btheta},(1)}}
\left[
\left\langle
\ell_{n,\hat{\btheta}}^{(3)}/n,\bH^{\otimes3}
\right\rangle^4
+\|\bH\|^8+\|\bH\|^4
\right],
\label{eq:r_n1_square_untruncate}
\end{align}
where $a_n=o(1)$ is a deterministic sequence independent
of the realization of $\hat{\bOmega}$ on
$\widetilde{A}_{n,5}$.
By the definition of $o(1)$, for any $\epsilon>0$,
there exists $N_\epsilon\in\mathbb{N}$ such that
$|a_n|<\epsilon$ for all $n\geq N_\epsilon$.
Since $P_0^n(\widetilde{A}_{n,5})=1-o(1)$, we have,
for all $n\geq N_\epsilon$,
\[
P_0^n(|a_n|>\epsilon)
\leq P_0^n(\widetilde{A}_{n,5}^c)
=o(1).
\]
Hence, by the definition of stochastic little-o notation,
$a_n=\mo(1)$, and the factor $1+a_n$ in
\eqref{eq:r_n1_square_untruncate} can be written as
$1+\mo(1)$.
This step reduces the analysis of moments under the
truncated Gaussian density to that under its untruncated
counterpart. For the second and third terms
in~\eqref{eq:r_n1_square_untruncate}, on the event
$\widetilde{A}_{n,5}$, the eigenvalue condition in
Lemma~\ref{lemma:standard_Gaussian_moment} holds.
Consequently, applying this lemma yields
\[
\mathbb{E}_{\bar q_{n,\hat{\btheta},(1)}}[\|\bH\|^8]
=\mathcal{O}(d^4),
\qquad
\mathbb{E}_{\bar q_{n,\hat{\btheta},(1)}}[\|\bH\|^4]
=\mathcal{O}(d^2).
\]
By the definition of $\mathcal{O}(\cdot)$, there exists
a constant $C_5>0$, independent of $n$ and $d$, such that,
for all sufficiently large $n$, on $\widetilde{A}_{n,5}$,
\[
\mathbb{E}_{\bar q_{n,\hat{\btheta},(1)}}[\|\bH\|^8]
\leq C_5d^4,
\qquad
\mathbb{E}_{\bar q_{n,\hat{\btheta},(1)}}[\|\bH\|^4]
\leq C_5d^2.
\]
Since $P_0^n(\widetilde{A}_{n,5})=1-o(1)$, we have
\begin{align*}
P_0^n\left(
\mathbb{E}_{\bar q_{n,\hat{\btheta},(1)}}[\|\bH\|^8]
>C_5d^4
\right)
&\leq P_0^n(\widetilde{A}_{n,5}^c)=o(1),\\
P_0^n\left(
\mathbb{E}_{\bar q_{n,\hat{\btheta},(1)}}[\|\bH\|^4]
>C_5d^2
\right)
&\leq P_0^n(\widetilde{A}_{n,5}^c)=o(1).
\end{align*}
Hence, we obtain
\begin{equation}
\label{eq:gaussian_moment}
\mathbb{E}_{\bar q_{n,\hat{\btheta},(1)}}[\|\bH\|^8]
=\mO(d^4),
\qquad
\mathbb{E}_{\bar q_{n,\hat{\btheta},(1)}}[\|\bH\|^4]
=\mO(d^2).
\end{equation}
It therefore remains to bound the fourth moment of the
third-order tensor contraction
in~\eqref{eq:r_n1_square_untruncate}. 

A direct application of Assumption~\ref{ass:bound} yields
a fourth-moment bound of order $\mO(d^6)$. To obtain
a sharper dependence on the dimension, we first apply
the Gaussian Poincaré inequality to bound the second
moment of the third-order tensor contraction, and then
invoke the Gaussian hypercontractivity inequality to
control its fourth moment. Consider the smooth mapping $f:\mathbb{R}^d\to\mathbb{R}$
defined by
\[
f(\bh)=\left\langle
\ell_{n,\hat{\btheta}}^{(3)}/n,\bh^{\otimes3}
\right\rangle.
\]
Applying the Gaussian Poincaré inequality under
Assumption~\ref{ass:bound}, we obtain
\begin{align*}
\operatorname{Var}_{\bar q_{n,\hat{\btheta},(1)}}[f(\bH)]
&\leq
\mathbb{E}_{\bar q_{n,\hat{\btheta},(1)}}
[\nabla f(\bH)^\top\hat{\bOmega}\nabla f(\bH)]\\
&\leq
\lambda_{\max}(\hat{\bOmega})
\mathbb{E}_{\bar q_{n,\hat{\btheta},(1)}}
[\|\nabla f(\bH)\|^2]\\
&\leq
\frac{1}{\bar{\eta}_1}
\mathbb{E}_{\bar q_{n,\hat{\btheta},(1)}}
[\|\nabla f(\bH)\|^2].
\end{align*}
Since $f$ is odd and $\bar q_{n,\hat{\btheta},(1)}$
is symmetric about zero, we have
$\mathbb{E}_{\bar q_{n,\hat{\btheta},(1)}}[f(\bH)]=0$.
Consequently,
\begin{equation}
\label{eq:odd_poly_second}
\mathbb{E}_{\bar q_{n,\hat{\btheta},(1)}}[f(\bH)^2]
\leq
\frac{1}{\bar{\eta}_1}
\mathbb{E}_{\bar q_{n,\hat{\btheta},(1)}}
[\|\nabla f(\bH)\|^2].
\end{equation}
By the symmetry of $\ell_{n,\hat{\btheta}}^{(3)}$
and the spectral norm bound in Assumption~\ref{ass:bound},
we have, uniformly over $\bh\in\mathbb{R}^d$,
\begin{align*}
\|\nabla_{\bh}f(\bh)\|
&=
\left\|\nabla_{\bh}
\left\langle
\ell_{n,\hat{\btheta}}^{(3)}/n,\bh^{\otimes3}
\right\rangle\right\|\\
&=3\left\|
\bh^\top(\ell_{n,\hat{\btheta}}^{(3)}/n)\bh
\right\|\\
&\leq3L\|\bh\|^2.
\end{align*}
Combining this bound with~\eqref{eq:odd_poly_second}
yields
\begin{equation}
\label{eq:second_moment_third}
\mathbb{E}_{\bar q_{n,\hat{\btheta},(1)}}[f(\bH)^2]
\leq
\frac{9L^2}{\bar{\eta}_1}
\mathbb{E}_{\bar q_{n,\hat{\btheta},(1)}}[\|\bH\|^4]
=\mO(d^2),
\end{equation}
where the last equality follows from
Lemma~\ref{lemma:standard_Gaussian_moment}.
Since $f$ is a polynomial of degree three, the Gaussian
hypercontractivity inequality yields
\begin{align*}
\left\{
\mathbb{E}_{\bar q_{n,\hat{\btheta},(1)}}[f(\bH)^4]
\right\}^{1/4}
&\leq
3^{3/2}
\left\{
\mathbb{E}_{\bar q_{n,\hat{\btheta},(1)}}[f(\bH)^2]
\right\}^{1/2}.
\end{align*}
Consequently, by~\eqref{eq:second_moment_third},
\begin{equation*}
\mathbb{E}_{\bar q_{n,\hat{\btheta},(1)}}[f(\bH)^4]
\leq
3^6
\left\{
\mathbb{E}_{\bar q_{n,\hat{\btheta},(1)}}[f(\bH)^2]
\right\}^{2}
=\mO(d^4).
\end{equation*}
Combining this bound with~\eqref{eq:gaussian_moment}
and~\eqref{eq:r_n1_square_untruncate}, we finally obtain
\begin{align*}
&\mathbb{E}_{\bar q_{n,\hat{\btheta},(1)}^{\tilde{\bK}_n}}
\left[
\left\langle
\ell_{n,\hat{\btheta}}^{(3)}/n,\bH^{\otimes3}
\right\rangle^4
+\|\bH\|^8+\|\bH\|^4
\right]\\
&\quad\leq
(1+\mo(1))
\{\mO(d^4)+\mO(d^4)+\mO(d^2)\}
=\mO(d^4).
\end{align*}
Hence, by~\eqref{eq:r_n1_square}, we obtain
\[
\mathbb{E}_{\bar q_{n,\hat{\btheta},(1)}^{\tilde{\bK}_n}}
[\tilde{r}_{n,1}(\bH)^2]
=\mO(d^4/n^2).
\]

Finally, since $d=o(n^{1/3}/\log n)$, we have
$\Delta_{r,1}\leq
2\sup_{\bh\in\widetilde{\bK}_n}|\tilde{r}_{n,1}(\bh)|
=\mo(1)$.
The continuous mapping theorem then yields
$e^{\Delta_{r,1}}=1+\mo(1)$.
Consequently,
\[
\mathcal{D}\!\left(
\bar q^{\widetilde{\bK}_n}_{n,\widehat\btheta,(1)}
\Vert
\bar\pi^{\widetilde{\bK}_n}_{n,\widehat\btheta}
\right)
\leq
(1+\mo(1))\mO(d^4/n^2)
=\mO(d^4/n^2).
\]
As established in the preceding proofs, the contributions
to the divergences from outside $\widetilde{\bK}_n$
are of order $\mo(n^{-2})$ and are therefore asymptotically
negligible relative to the above bound. This completes the proof.

\end{proof}

\begin{theorem}
    \MainTheoremStatementt
\end{theorem}

\begin{proof}
Following the arguments used to establish posterior contraction
in \citet{pozza2026skew}, we obtain
$\bar{\Pi}_n(\widetilde{\bK}_n^c)=\mo(n^{-2m})$.

Next, for any integer $k\geq1$, consider the even-order Taylor
polynomial of $e^x$, defined as $g_{2k}(x)=\sum_{i=0}^{2k}x^i/i!$.
By Taylor's theorem, $g_{2k}(x)>0$ for all $x\in\mathbb{R}$.
Moreover, since $g_{2k}(0)=1$ and $g_{2k}(x)\to+\infty$ as
$|x|\to\infty$, there exists a sufficiently large constant
$C_0>0$ such that $g_{2k}(x)>1$ whenever $|x|>C_0$.
By continuity of $g_{2k}$ on the compact interval $[-C_0,C_0]$,
the extreme value theorem ensures the existence of some
$x^\ast\in[-C_0,C_0]$ satisfying
$0<g_{2k}(x^\ast)=\min_{x\in[-C_0,C_0]}g_{2k}(x)\leq1$.
Consequently,
\begin{equation}
\label{eq:lower_bound_evenpoly}
    C_1^{(k)}
:=
\inf_{x\in\mathbb{R}}g_{2k}(x)
=
\inf_{x\in\mathbb{R}}\sum_{i=0}^{2k}\frac{x^i}{i!}
=
g_{2k}(x^\ast)>0.
\end{equation}

Returning to the proposed polynomial $f_m(\bh)$, observe that,
for each fixed $j$, the summation over $i$ yields an even-order
Taylor polynomial of the exponential function, multiplied by a
nonnegative even power. Since each such Taylor polynomial is
strictly positive on $\mathbb{R}$, retaining only the term
corresponding to $j=0$ yields
\begin{equation}
\label{eq:lower_bound_fm}
    f_m(\bh)
\geq
\inf_{x\in\mathbb{R}}
\sum_{i=0}^{2\lfloor m/2\rfloor}\frac{x^i}{i!}
>0,
\end{equation}
where the strict positivity of the infimum follows from the
preceding result~\eqref{eq:lower_bound_evenpoly} for $m\geq2$ and trivially holds for $m=1$. Consequently, we have
\begin{align}
\label{eq:bound_expectation}
\mathbb{E}_{\boldsymbol{0},\widehat{\bOmega}}\{f_m(\bh)\}
&=
\int_{\mathbb{R}^d}f_m(\bh)
\phi_d(\bh;\boldsymbol{0},\widehat{\bOmega})\,d\bh \nonumber\\
&\geq
C_1^{(\lfloor m/2\rfloor)}
\int_{\mathbb{R}^d}
\phi_d(\bh;\boldsymbol{0},\widehat{\bOmega})\,d\bh\nonumber\\
&=
C_1^{(\lfloor m/2\rfloor)}>0.
\end{align}
By Assumption~\ref{ass:bound1}, on the event $\widetilde{A}_{n,7}$
with $P_0^n(\widetilde{A}_{n,7})=1-o(1)$, the curvature and
derivative tensor bounds hold. Since $f_m(\bh)$ is a polynomial
of fixed degree with uniformly bounded coefficients on this event,
there exists a constant $C_2>0$ such that
\begin{equation}
\label{eq:upper_bound_fm}
\log f_m(\bh)
\leq C_2\{1+\log(1+\|\bh\|)\},
\end{equation}
uniformly over $\bh\in\mathbb{R}^d$. Combining
\eqref{eq:lower_bound_fm} and \eqref{eq:upper_bound_fm} then yields
\begin{equation}
\label{eq:uniformbound_fm}
|\log f_m(\bh)|
\leq C_3\{1+\log(1+\|\bh\|)\},
\end{equation}
uniformly over $\bh\in\mathbb{R}^d$ on $\widetilde{A}_{n,7}$,
for some constant $C_3>0$.

On the event $\widetilde{A}_{n,0}\cap\widetilde{A}_{n,7}$,
Assumption~\ref{ass:bound1} ensures that
$\lambda_{\min}(\widehat{\bOmega}^{-1})>\bar{\eta}_1$.
Hence, on $\widetilde{\bK}_n^c=\{\bh:\|\bh\|\geq 2M_n\sqrt{d}\}$,
by \eqref{eq:uniformbound_fm}, we have
\begin{align*}
\sup_{\bh\in\widetilde{\bK}_n^c}
\frac{|\log f_m(\bh)|}
{\bh^\top\widehat{\bOmega}^{-1}\bh/2}
&\leq
\sup_{\bh\in\widetilde{\bK}_n^c}
\frac{C_3\{1+\log(1+\|\bh\|)\}}
{\bar{\eta}_1\|\bh\|^2/2}\\
&=
\mO\left(
\frac{\log(1+2M_n\sqrt{d})}{M_n^2d}
\right)
=\mo(1).
\end{align*}
Consequently, defining the event
\begin{equation*}
\widetilde{A}_{n,9}
:=
\widetilde{A}_{n,0}\cap\widetilde{A}_{n,7}
\cap
\left\{
\inf_{\bh\in\widetilde{\bK}_n^c}
\left(
1-\frac{\log f_m(\bh)}
{\bh^\top\widehat{\bOmega}^{-1}\bh/2}
\right)
>\frac{3}{4}
\right\},
\end{equation*}
we have $P_0^n(\widetilde{A}_{n,9})=1-o(1)$.
This argument follows the reasoning preceding equation (A.10)
in \citet{pozza2026skew}, with the exception that we adopt
a threshold of $3/4$ rather than $1/2$ to eliminate the
exponential dependence on $d$ in the subsequent contraction
bound for the approximation. Specifically, in equation (A.10),
\citet{pozza2026skew} absorb the factor $2^{d/2}$ into a
multiplicative constant, which is justified when $d$ is fixed.
However, when $d$ is allowed to increase with $n$, this factor
can no longer be treated as a constant, and the resulting
bound does not directly justify the dimensional growth
condition $d=o(n^{1/3})$, up to a logarithmic factor, stated
in their Remark~6. Our choice of threshold addresses this
issue by absorbing the factor $2^{d/2}$ into the exponentially
decaying term, thereby yielding a contraction bound with a
multiplicative constant independent of $d$.  Then, on the event $\widetilde{A}_{n,9}$,
by \eqref{eq:bound_expectation}, we have
\begin{align*}
P_{\bar{q}_{n,\widehat{\btheta},(m)}}(\widetilde{\bK}_n^c)
&=
\int_{\widetilde{\bK}_n^c}
\frac{
\phi_d(\bh;\boldsymbol{0},\widehat{\bOmega})f_m(\bh)
}{
\mathbb{E}_{\boldsymbol{0},\widehat{\bOmega}}\{f_m(\bh)\}
}\,d\bh\\
&\leq
\frac{1}{C_1^{(\lfloor m/2\rfloor)}}
\int_{\widetilde{\bK}_n^c}
\phi_d(\bh;\boldsymbol{0},\widehat{\bOmega})
\exp\left(\frac{1}{8}\bh^\top
\widehat{\bOmega}^{-1}\bh\right)\,d\bh\\
&=
\frac{2^{d/2}}{C_1^{(\lfloor m/2\rfloor)}}
\int_{\widetilde{\bK}_n^c}
\exp\left(-\frac{1}{8}\bh^\top
\widehat{\bOmega}^{-1}\bh\right)
\phi_d(\bh;\boldsymbol{0},2\widehat{\bOmega})\,d\bh.
\end{align*}
Since $\lambda_{\min}(\widehat{\bOmega}^{-1})>\bar{\eta}_1$
and $\|\bh\|\geq 2M_n\sqrt{d}$ for all
$\bh\in\widetilde{\bK}_n^c$, we have, for sufficiently large $n$,
\[
2^{d/2}
\exp\left(-\frac{1}{8}\bh^\top
\widehat{\bOmega}^{-1}\bh\right)
\leq
\left(2n^{-\bar{\eta}_1c_0}\right)^{d/2}
\leq 1,
\]
uniformly over $\bh\in\widetilde{\bK}_n^c$. Consequently,
\begin{align*}
P_{\bar{q}_{n,\widehat{\btheta},(m)}}(\widetilde{\bK}_n^c)
&\leq
\frac{2^{d/2}}{C_1^{(\lfloor m/2\rfloor)}}
\int_{\widetilde{\bK}_n^c}
\exp\left(-\frac{1}{8}\bh^\top
\widehat{\bOmega}^{-1}\bh\right)
\phi_d(\bh;\boldsymbol{0},2\widehat{\bOmega})\,d\bh\\
&\leq
\frac{1}{C_1^{(\lfloor m/2\rfloor)}}
P_{\boldsymbol{0},2\widehat{\bOmega}}
(\|\bh\|>2M_n\sqrt{d}),
\end{align*}
where $P_{\boldsymbol{0},2\widehat{\bOmega}}$ denotes the Gaussian
probability measure with mean $\boldsymbol{0}$ and covariance
matrix $2\widehat{\bOmega}$. In particular, the multiplicative
constant in the above bound is independent of $d$.

Following the arguments in \citet{pozza2026skew} concerning
Gaussian tail probabilities and invoking Lemma~D.4 of
\citet{durante2024skewed}, we obtain, for sufficiently large $n$,
\begin{align*}
P_{\bar{q}_{n,\widehat{\btheta},(m)}}(\widetilde{\bK}_n^c)
&\leq
\frac{1}{C_1^{(\lfloor m/2\rfloor)}}
P_{\boldsymbol{0},2\widehat{\bOmega}}
(\|\bh\|>2M_n\sqrt{d})\\
&\leq
\frac{2}{C_1^{(\lfloor m/2\rfloor)}}
n^{-2(\bar{\eta}_1/2)c_0}\\
&=
\frac{2}{C_1^{(\lfloor m/2\rfloor)}}
n^{-\bar{\eta}_1c_0},
\end{align*}
on the event $\widetilde{A}_{n,9}$.
Choosing $c_0>2m/\bar{\eta}_1$ ensures that the last
expression is $\mo(n^{-2m})$. Hence, for every $\epsilon>0$,
proceeding as in equation (A.11) of \citet{pozza2026skew},
we obtain
\begin{equation*}
P_0^n\left(
n^{2m}P_{\bar{q}_{n,\widehat{\btheta},(m)}}(\widetilde{\bK}_n^c)
>\epsilon
\right)
=
P_0^n\left(
\left\{
n^{2m}P_{\bar{q}_{n,\widehat{\btheta},(m)}}(\widetilde{\bK}_n^c)
>\epsilon
\right\}
\cap\widetilde{A}_{n,9}
\right)+o(1)
=o(1),
\end{equation*}
where the first equality follows from
$P_0^n(\widetilde{A}_{n,9}^c)=o(1)$.
Therefore,
$P_{\bar{q}_{n,\widehat{\btheta},(m)}}(\widetilde{\bK}_n^c)
=o_{P_0^n}(n^{-2m})$.

Next, by Lemma~\ref{lem:higher_order_expansion}, the remainder
$\tilde{r}_{n,m}(\bh)$ can be equivalently expressed as
\begin{equation*}
\tilde{r}_{n,m}(\bh)
=
\log\left\{
\frac{\bar{\pi}_{n,\widehat{\btheta}}(\bh)}
{\bar{\pi}_{n,\widehat{\btheta}}(\boldsymbol{0})}
\right\}
-
\log\left\{
\frac{\bar{q}_{n,\widehat{\btheta},(m)}(\bh)}
{\bar{q}_{n,\widehat{\btheta},(m)}(\boldsymbol{0})}
\right\},
\end{equation*}
with
\begin{equation}
\label{eq:r_n_bound_m}
\sup_{\bh\in\widetilde{\bK}_n}
|\tilde{r}_{n,m}(\bh)|
=
O_{P_0^n}\left(\frac{M_n^{6m}d^{3m}}{n^m}\right).
\end{equation}

The tail moment bound established in
Lemma~\ref{lemma: posterior tail moment bound},
together with the corresponding approximation tail bounds,
ensures that the contributions to the divergences from outside
$\widetilde{\bK}_n$ are of order $\mo(n^{-2m})$.
It therefore suffices to control the contributions from
within $\widetilde{\bK}_n$. Having established the contraction bounds for both the
symmetrized posterior and its symmetric approximation,
together with the uniform bound on the local discrepancy
between their log-density ratios in~\eqref{eq:r_n_bound_m},
the desired error bounds follow directly from the arguments
used in the proof of Theorem~\ref{theorem1}. This completes the proof.
    
\end{proof}

\section{Proofs of Lemmas}

\begin{lemma}
    \label{lem:general variance-based divergence}
Let $p$ and $q$ be probability densities on a common support
$\mathcal X\subseteq\mathbb R^d$ satisfying
\[
p(\bx)
=
\frac{q(\bx)\exp\{r(\bx)\}}
{\mathbb E_q[\exp\{r(\bX)\}]},
\]
where $r:\mathcal X\to\mathbb R$ is a bounded measurable
function and $\bX\sim q$. Let
$\Delta_r
=
\sup_{\bx\in\mathcal X}r(\bx)
-
\inf_{\bx\in\mathcal X}r(\bx)$.
Then
\[
\mathcal{D}(p\Vert q)
\leq
\frac{1}{2}\exp(\Delta_r)
\operatorname{Var}_q\{r(\bX)\},
\]
where $\mathcal{D}$ denotes any of the KL, reverse-KL,
or $\alpha$-divergences with $\alpha\in(0,1)$.
In particular, if $\sup_{\bx\in\mathcal X}|r(\bx)|\leq\epsilon$
for some $\epsilon\geq0$, then
\[
\mathcal{D}(p\Vert q)
\leq
\frac{1}{2}\exp(2\epsilon)
\operatorname{Var}_q\{r(\bX)\}.
\]
\end{lemma}

\begin{proof}

Let $\psi(t)=\log\mathbb{E}_q[e^{t r(\bX)}]$ denote
the cumulant generating function of $r(\bX)$ under $q$,
and define the exponentially tilted density
\[
q_t(\bx)=e^{t r(\bx)-\psi(t)}q(\bx),
\qquad t\in[0,1].
\]
By construction, $q_0(\bx)=q(\bx)$ and $q_1(\bx)=p(\bx)$.
Since $r(\bX)$ is bounded, differentiation under the
integral sign is justified by the dominated convergence
theorem, yielding
\begin{align}
\psi'(t)
&=
\frac{\mathbb{E}_q[r(\bX)e^{tr(\bX)}]}
{\mathbb{E}_q[e^{tr(\bX)}]}
=\mathbb{E}_{q_t}[r(\bX)],
\label{eq:first_order_logcumu}\\
\psi''(t)
&=
\frac{\mathbb{E}_q[r(\bX)^2e^{tr(\bX)}]}
{\mathbb{E}_q[e^{tr(\bX)}]}
-
\left\{
\frac{\mathbb{E}_q[r(\bX)e^{tr(\bX)}]}
{\mathbb{E}_q[e^{tr(\bX)}]}
\right\}^2
\nonumber\\
&=\operatorname{Var}_{q_t}\{r(\bX)\}.
\label{eq:second_order_logcumu}
\end{align}
For every $t\in[0,1]$, we have, $q$-almost surely,
\begin{align}
\frac{q_t(\bx)}{q(\bx)}
&=
\frac{e^{tr(\bx)}}{\mathbb{E}_q[e^{tr(\bX)}]}
\leq
\frac{e^{t\sup_{\bx\in\mathcal X}r(\bx)}}
{e^{t\inf_{\bx\in\mathcal X}r(\bx)}}
\nonumber\\
&=e^{t\Delta_r}\leq e^{\Delta_r}.
\label{eq:q_t/q}
\end{align}
By the variational characterisation of the variance,
\begin{equation}
\label{eq:exponentially_tilt_variance}
\operatorname{Var}_{q_t}[r(\bX)]
=\inf_{c\in\mathbb R}
\mathbb{E}_{q_t}[(r(\bX)-c)^2].
\end{equation}
Taking $c=\mathbb{E}_q[r(\bX)]$ and applying
the density ratio bound in~\eqref{eq:q_t/q}, we obtain
\begin{align}
\operatorname{Var}_{q_t}[r(\bX)]
&\leq
\mathbb{E}_{q_t}
[(r(\bX)-\mathbb{E}_q[r(\bX)])^2]
\nonumber\\
&\leq
e^{\Delta_r}\mathbb{E}_q
[(r(\bX)-\mathbb{E}_q[r(\bX)])^2]
\nonumber\\
&=
e^{\Delta_r}\operatorname{Var}_q[r(\bX)], \label{eq:variance_inequality}
\end{align}
uniformly over $t\in[0,1]$. Combining~\eqref{eq:second_order_logcumu}
and~\eqref{eq:variance_inequality}, we obtain
\begin{equation}
\label{eq:uniform_variance_bound}
\sup_{t\in[0,1]}\psi''(t)
\leq e^{\Delta_r}\operatorname{Var}_q[r(\bX)].
\end{equation}

\noindent\textbf{Proof for the KL and reverse-KL divergences.} For the KL divergence from $q$ to $p$, we have
\begin{align*}
\mathrm{KL}(q\|p)
&=\mathbb{E}_q\left[\log\frac{q(\bX)}{p(\bX)}\right]\\
&=\log\mathbb{E}_q[e^{r(\bX)}]-\mathbb{E}_q[r(\bX)]\\
&=\psi(1)-\psi'(0)\\
&=\int_0^1(1-t)\psi''(t)\,dt\\
&\leq\frac{1}{2}\sup_{t\in[0,1]}\psi''(t)\\
&\leq\frac{1}{2}e^{\Delta_r}\operatorname{Var}_q[r(\bX)],
\end{align*}
where the fourth equality follows from Taylor's theorem
with the integral remainder and $\psi(0)=0$, and the
final inequality follows from~\eqref{eq:uniform_variance_bound}.

Similarly, for the reverse-KL divergence, we have
\begin{align*}
\mathrm{KL}(p\|q)
&=\mathbb{E}_p[r(\bX)]-\log\mathbb{E}_q[e^{r(\bX)}]\\
&=\psi'(1)-\psi(1).
\end{align*}
Using integration by parts and $\psi(0)=0$, we obtain
\begin{align*}
\int_0^1 t\psi''(t)\,dt
&=[t\psi'(t)]_0^1-\int_0^1\psi'(t)\,dt\\
&=\psi'(1)-\psi(1).
\end{align*}
Consequently,
\begin{align*}
\mathrm{KL}(p\|q)
&=\int_0^1 t\psi''(t)\,dt\\
&\leq\frac{1}{2}\sup_{t\in[0,1]}\psi''(t)\\
&\leq\frac{1}{2}e^{\Delta_r}
\operatorname{Var}_q[r(\bX)],
\end{align*}
where the final inequality follows
from~\eqref{eq:uniform_variance_bound}.

\noindent\textbf{Proof for the $\alpha$-divergences with $\alpha \in (0,1)$.} For the $\alpha$-divergence with $\alpha\in(0,1)$,
we have
\begin{align*}
\int_{\mathcal X}p(\bx)^\alpha q(\bx)^{1-\alpha}\,d\bx
&=\mathbb{E}_q\left[
\left\{\frac{p(\bX)}{q(\bX)}\right\}^{\alpha}
\right]\\
&=\frac{\mathbb{E}_q[e^{\alpha r(\bX)}]}
{\{\mathbb{E}_q[e^{r(\bX)}]\}^{\alpha}}\\
&=\exp\{\psi(\alpha)-\alpha\psi(1)\}.
\end{align*}
Consequently,
\begin{equation}
\label{eq:alpha-divergnce}
D_\alpha(p\|q)
=
\frac{1-\exp\{\psi(\alpha)-\alpha\psi(1)\}}
{\alpha(1-\alpha)}.
\end{equation}
Since $\psi''(t)=\operatorname{Var}_{q_t}\{r(\bX)\}\geq0$
by~\eqref{eq:second_order_logcumu}, $\psi$ is convex.
Together with $\psi(0)=0$, this implies
\[
\psi(\alpha)
\leq(1-\alpha)\psi(0)+\alpha\psi(1)
=\alpha\psi(1).
\]
Hence, $\alpha\psi(1)-\psi(\alpha)\geq0$.
Applying the inequality $1-e^{-x}\leq x$ for $x\geq0$
to~\eqref{eq:alpha-divergnce}, we obtain
\begin{equation}
\label{eq:alpha_divergence_reformula}
D_\alpha(p\|q)
\leq
\frac{\alpha\psi(1)-\psi(\alpha)}{\alpha(1-\alpha)}.
\end{equation}
Define the auxiliary function
\[
g(t)=\frac{1}{2}
\left\{\sup_{u\in[0,1]}\psi''(u)\right\}t^2-\psi(t).
\]
Since $g''(t)=\sup_{u\in[0,1]}\psi''(u)-\psi''(t)\geq0$,
$g$ is convex. Together with $\psi(0)=0$, this implies
\begin{align*}
g(\alpha)
&\leq(1-\alpha)g(0)+\alpha g(1),\\
\frac{\alpha^2}{2}\sup_{t\in[0,1]}\psi''(t)-\psi(\alpha)
&\leq\alpha\left\{
\frac{1}{2}\sup_{t\in[0,1]}\psi''(t)-\psi(1)
\right\},
\end{align*}
which yields
\[
\alpha\psi(1)-\psi(\alpha)
\leq\frac{\alpha(1-\alpha)}{2}
\sup_{t\in[0,1]}\psi''(t).
\]
Combining this inequality
with~\eqref{eq:alpha_divergence_reformula}
and~\eqref{eq:uniform_variance_bound}, we obtain
\[
D_\alpha(p\|q)
\leq
\frac{\alpha\psi(1)-\psi(\alpha)}{\alpha(1-\alpha)}
\leq\frac{1}{2}\sup_{t\in[0,1]}\psi''(t)
\leq\frac{1}{2}e^{\Delta_r}
\operatorname{Var}_q[r(\bX)].
\]

\end{proof}

\begin{lemma}
\label{lemma:truncate_to_untruncate}
Suppose $\bX\sim\mathcal{N}_d(\mathbf{0},\bOmega)$
with density $\phi_d$, where $\bOmega$ is positive
definite with its largest eigenvalue bounded above by
a constant $\bar{\eta}$ independent of $n$ and $d$.
Let $\phi_d^{\widetilde{\bK}_n}$ denote the density obtained
by truncating $\phi_d$ to the set
\[
\widetilde{\bK}_n
=\{\bx\in\mathbb{R}^d:\|\bx\|\leq 2M_n\sqrt{d}\},
\]
where $M_n=\sqrt{c_0\log n}$ for some constant $c_0>0$.
Then, for any nonnegative measurable function $G$,
\[
\mathbb{E}_{\phi_d^{\widetilde{\bK}_n}}[G(\bX)]
\leq(1+o(1))\mathbb{E}_{\phi_d}[G(\bX)].
\]
\end{lemma}

\begin{proof}

Since $G$ is nonnegative, we have
\begin{align*}
\mathbb{E}_{\phi_d^{\widetilde{\bK}_n}}[G(\bX)]
&=
\frac{\int_{\widetilde{\bK}_n}
G(\bx)\phi_d(\bx;\mathbf{0},\bOmega)\,d\bx}
{P_{\phi_d}(\widetilde{\bK}_n)}\\
&\leq
\frac{\int_{\mathbb{R}^d}
G(\bx)\phi_d(\bx;\mathbf{0},\bOmega)\,d\bx}
{P_{\phi_d}(\widetilde{\bK}_n)}\\
&=
\frac{\mathbb{E}_{\phi_d}[G(\bX)]}
{P_{\phi_d}(\widetilde{\bK}_n)},
\end{align*}
where
$P_{\phi_d}(\widetilde{\bK}_n)
=\int_{\widetilde{\bK}_n}
\phi_d(\bx;\mathbf{0},\bOmega)\,d\bx$
    denotes the Gaussian probability mass of $\widetilde{\bK}_n$.

By Markov's inequality, we have
\begin{align*}
P_{\phi_d}(\widetilde{\bK}_n^c)
&=P_{\phi_d}(\|\bX\|>2M_n\sqrt{d})\\
&=P_{\phi_d}(\|\bX\|^2>4M_n^2d)\\
&\leq\frac{\mathbb{E}_{\phi_d}[\|\bX\|^2]}{4M_n^2d}\\
&=\frac{\operatorname{tr}(\bOmega)}{4M_n^2d}\\
&\leq\frac{\bar{\eta}}{4M_n^2}
=o(1),
\end{align*}
where the last inequality follows from the upper bound
on the largest eigenvalue of $\hat{\bOmega}$.
Consequently, $P_{\phi_d}(\widetilde{\bK}_n)=1-o(1)$,
and hence
\[
\mathbb{E}_{\phi_d^{\widetilde{\bK}_n}}[G(\bX)]
\leq
\frac{\mathbb{E}_{\phi_d}[G(\bX)]}
{P_{\phi_d}(\widetilde{\bK}_n)}
=(1+o(1))\mathbb{E}_{\phi_d}[G(\bX)].
\]
    
\end{proof}

\begin{lemma}
\label{lemma:standard_Gaussian_moment}
Suppose $\bX\sim\mathcal{N}_d(\mathbf{0},\bOmega)$,
where $\bOmega$ is positive definite with its largest
eigenvalue bounded above by a constant $\bar{\eta}$
independent of $d$. Then, for any fixed positive integer $k$,
\[
\mathbb{E}_{\mathbf{0},\bOmega}
[\|\bX\|^{2k}]=\mathcal{O}(d^k).
\]
\end{lemma}

\begin{proof}
Let $Y=\|\bOmega^{-1/2}\bX\|^2\sim\chi_d^2$.
By the upper bound on the largest eigenvalue of
$\bOmega$, we have
\begin{align*}
\|\bX\|^2
&\leq \|\bOmega\|
\|\bOmega^{-1/2}\bX\|^2\\
&\leq \bar{\eta}Y.
\end{align*}
Consequently, using the moments of the chi-squared
distribution, we obtain
\begin{align*}
\mathbb{E}_{\mathbf{0},\bOmega}[\|\bX\|^{2k}]
&\leq \bar{\eta}^k\mathbb{E}[Y^k]\\
&=\bar{\eta}^k\prod_{j=0}^{k-1}(d+2j)\\
&=\mathcal{O}(d^k),
\end{align*}
where the last equality follows since $k$ is fixed
and $\bar{\eta}$ is independent of $d$.
\end{proof}

\begin{lemma}
\label{lem:higher_order_expansion}
Let $\bh=\sqrt{n}(\btheta-\widehat{\btheta})$,
where $\widehat{\btheta}$ denotes the MAP, and
$\widetilde{\bK}_n=\{\bh:\|\bh\|<2M_n\sqrt{d}\}$
with $M_n=\sqrt{c_0\log n}$ for some fixed $c_0>0$.
Moreover, let
$\tilde{\ell}_n(\btheta)=\log\{\pi(\btheta)L(\btheta;\by_{1:n})\}$
denote the unnormalized log-posterior, and define
\begin{equation}
\label{eq:remainder_1}
\tilde{r}_{n,m}(\bh)
:=
\log\left[
\frac{1}{2}
\left\{
e^{\tilde{\ell}_n(\widehat{\btheta}+\bh/\sqrt{n})
-\tilde{\ell}_n(\widehat{\btheta})}
+
e^{\tilde{\ell}_n(\widehat{\btheta}-\bh/\sqrt{n})
-\tilde{\ell}_n(\widehat{\btheta})}
\right\}
\right]
+
\frac{1}{2}\bh^\top\widehat{\bOmega}^{-1}\bh
-\log f_m(\bh).
\end{equation}
with $\widehat{\bOmega}^{-1}=\bJ_{\widehat{\btheta}}/n$
and $f_m(\bh)$ as defined in
\eqref{eq:higher_order_polynomial},
where $m \geq 1$ is a fixed integer. Then, under Assumption~\ref{ass:bound1} and the dimensional
growth condition $d=o(n^{1/3}/\log n)$, we have
\begin{equation}
\label{eq:remainder_bound_1}
\tilde{r}_{n,m}
:=
\sup_{\bh\in\widetilde{\bK}_n}
|\tilde{r}_{n,m}(\bh)|
=
O_{P_0^n}\left(
\frac{M_n^{6m}d^{3m}}{n^m}
\right).
\end{equation}
\end{lemma}

\begin{proof}
The proof follows by extending the arguments used in
Lemma~B.2 of \citet{pozza2026skew} to higher-order
expansions. For $m=1$, the expansion in \eqref{eq:remainder_bound_1}
remains valid and corresponds to the Gaussian approximation
considered in equation~(B.3) of Lemma~B.2 in
\citet{pozza2026skew}. We therefore restrict attention
to $m\geq2$ in the remainder of the proof. Throughout the proof, we work on the event $\widetilde{A}_{n,7}$
in Assumption~\ref{ass:bound1}, on which the curvature and derivative
bounds hold, with $P_0^n(\widetilde{A}_{n,7})=1-o(1)$.

By Assumption~\ref{ass:bound1}, the log-likelihood ratio
around $\widehat{\btheta}$ can be expanded as
\begin{equation*}
\ell_n(\widehat{\btheta}+\bh/\sqrt{n})
-\ell_n(\widehat{\btheta})
=
\sum_{k=1}^{2m+1}
\frac{\langle\ell_{n,\widehat{\btheta}}^{(k)},\bh^{\otimes k}\rangle}
{k!\,n^{k/2}}
+
\mO\left(\frac{\|\bh\|^{2m+2}\vee1}{n^m}\right).
\end{equation*}
Similarly, the Taylor expansion of the log-prior takes
the form
\begin{equation*}
\log\pi(\widehat{\btheta}+\bh/\sqrt{n})
-\log\pi(\widehat{\btheta})
=
\sum_{k=1}^{2m-1}
\frac{\langle\log\pi^{(k)}_{\widehat{\btheta}},\bh^{\otimes k}\rangle}
{k!\,n^{k/2}}
+
\mO\left(\frac{\|\bh\|^{2m}\vee1}{n^m}\right).
\end{equation*}
Combining the preceding two displays, for $m\geq2$,
the log-posterior ratio can be expressed as
\begin{equation}
\label{eq:higher_order_log_posterior_ratio}
\tilde{\ell}_n(\widehat{\btheta}+\bh/\sqrt{n})
-\tilde{\ell}_n(\widehat{\btheta})
=
\sum_{k=1}^{2m+1}
\frac{\langle\ba_{\widehat{\btheta}}^{(k)},\bh^{\otimes k}\rangle}
{k!\,n^{(k-2)/2}}
+
\mO\left(\frac{\|\bh\|^{2m+2}\vee1}{n^m}\right).
\end{equation}
Moreover, since $\widehat{\btheta}$ is the posterior mode, we have
$\ba_{\widehat{\btheta}}^{(1)}=\mathbf{0}$ and
$\ba_{\widehat{\btheta}}^{(2)}
=-\widehat{\bOmega}^{-1}$. Furthermore, let $\rho_{n,m}(\bh)$ denote the remainder term satisfying
$\rho_{n,m}(\bh)=\mO((\|\bh\|^{2m+2}\vee1)/n^m)$
uniformly over $\widetilde{\bK}_n$. Then
\begin{equation*}
\sup_{\bh\in\widetilde{\bK}_n}|\rho_{n,m}(\bh)|
=
\mO\left(\frac{M_n^{2m+2}d^{m+1}}{n^m}\right)
=
\mO\left(\left(\frac{M_n^6d^3}{n}\right)^m\right)
=\mo(1),
\end{equation*}
since $m\geq2$ and $d=o(n^{1/3}/\log n)$. Therefore, leveraging
\eqref{eq:higher_order_log_posterior_ratio} and
$e^x=1+\mathcal{O}(x)$ as $x\to0$, we obtain
\begin{align}
\label{eq:higher_order_symmetrized_expansion}
&
\frac{1}{2}
\Big[
\exp\left\{
\tilde{\ell}_n(\widehat{\btheta}+\bh/\sqrt{n})
-\tilde{\ell}_n(\widehat{\btheta})
\right\}
+
\exp\left\{
\tilde{\ell}_n(\widehat{\btheta}-\bh/\sqrt{n})
-\tilde{\ell}_n(\widehat{\btheta})
\right\}
\Big]\nonumber\\
&=
\frac{1}{2}
\exp\left\{
\sum_{k=1}^{m}
\frac{
\langle\ba_{\widehat{\btheta}}^{(2k)},
\bh^{\otimes 2k}\rangle
}{
(2k)!\,n^{k-1}
}
\right\}\times
\left[
\exp\left\{
\sum_{k=1}^{m}
\frac{
\langle\ba_{\widehat{\btheta}}^{(2k+1)},
\bh^{\otimes(2k+1)}\rangle
}{
(2k+1)!\,n^{(2k-1)/2}
}
\right\}
\right. +
\left.
\exp\left\{
-
\sum_{k=1}^{m}
\frac{
\langle\ba_{\widehat{\btheta}}^{(2k+1)},
\bh^{\otimes(2k+1)}\rangle
}{
(2k+1)!\,n^{(2k-1)/2}
}
\right\}
\right]\nonumber\\
&\quad\times
\left[
1+
\mO\left(
\frac{\|\bh\|^{2m+2}\vee1}{n^m}
\right)
\right].
\end{align}

We firstly consider the two exponential terms involving
the odd-order derivatives in the right-hand side of
\eqref{eq:higher_order_symmetrized_expansion}. To this
end, define
\begin{equation*}
R_m(\bh)
=
\sum_{k=1}^{m}
\frac{
\langle\ba_{\widehat{\btheta}}^{(2k+1)},
\bh^{\otimes(2k+1)}\rangle
}{
(2k+1)!\,n^{(2k-1)/2}
}.
\end{equation*}
By Assumption~\ref{ass:bound1}, the norms of the
coefficients $\ba_{\widehat{\btheta}}^{(k)}$,
$k=2,\ldots,2m+1$, are uniformly bounded on the
event $\widetilde{A}_{n,7}$. Since $R_m(-\bh)=-R_m(\bh)$, expanding the two
exponential terms through order $2m-1$ gives
\begin{align}
\label{eq:higher_order_odd_expansion}
&\frac{1}{2}
\left[
e^{R_m(\bh)}+e^{R_m(-\bh)}
\right]\nonumber\\
&=
1+
\sum_{j=1}^{m-1}
\frac{R_m(\bh)^{2j}}{(2j)!}
+
\mO\left(
\frac{\|\bh\|^{6m}\vee1}{n^m}
\right)\nonumber\\
&=
1+
\sum_{j=1}^{m-1}
\frac{1}{(2j)!}
\left(
\sum_{k=1}^{m}
\frac{
\langle\ba_{\widehat{\btheta}}^{(2k+1)},
\bh^{\otimes(2k+1)}\rangle
}{
(2k+1)!\,n^{(2k-1)/2}
}
\right)^{2j}
+
\mO\left(
\frac{\|\bh\|^{6m}\vee1}{n^m}
\right)\nonumber\\
&=
1+
\sum_{j=1}^{m-1}
\frac{1}{(2j)!}
\left(
\sum_{k=1}^{m-j-1}
\frac{
\langle\ba_{\widehat{\btheta}}^{(2k+1)},
\bh^{\otimes(2k+1)}\rangle
}{
(2k+1)!\,n^{(2k-1)/2}
}
\right.+
\left.
\frac{
\langle
\ell_{n,\widehat{\btheta}}^{(2m-2j+1)}/n,
\bh^{\otimes(2m-2j+1)}
\rangle
}{
(2m-2j+1)!\,n^{(2m-2j-1)/2}
}
\right)^{2j}
+
\mO\left(
\frac{\|\bh\|^{6m}\vee1}{n^m}
\right).
\end{align}
To justify the final equality in \eqref{eq:higher_order_odd_expansion},
suppose that we truncate the odd-order expansion starting from its
$t_1$th likelihood term, noting that the prior contribution of a given
degree decays at a faster rate than its likelihood counterpart.
When this term is omitted from one of the $2j$ factors, the remaining
$2j-1$ factors contribute a leading order of $n^{-(2j-1)/2}$. To ensure that the leading cross-term involving the
omitted term is of order $n^{-m}$, we require
$n^{-(2t_1-1)/2}n^{-(2j-1)/2}=n^{-m}$, which yields $t_1=m-j+1$.
Consequently, the highest degree retained in the odd-order likelihood
expansion is $2t_1-1=2m-2j+1$.

Now we consider the exponential term involving
the even-order derivatives in the right-hand side of
\eqref{eq:higher_order_symmetrized_expansion}.
Recalling that
$\ba_{\widehat{\btheta}}^{(2)}
=-\widehat{\bOmega}^{-1}$, we obtain
\begin{align}
\label{eq:higher_order_even_expansion}
&\exp\left\{
\sum_{k=1}^{m}
\frac{
\langle\ba_{\widehat{\btheta}}^{(2k)},
\bh^{\otimes 2k}\rangle
}{
(2k)!\,n^{k-1}
}
\right\}\nonumber\\
&=
\exp\left(
-\frac{1}{2}\bh^\top
\widehat{\bOmega}^{-1}\bh
\right)
\exp\left\{
\sum_{k=2}^{m}
\frac{
\langle\ba_{\widehat{\btheta}}^{(2k)},
\bh^{\otimes 2k}\rangle
}{
(2k)!\,n^{k-1}
}
\right\}\nonumber\\
&=
\exp\left(
-\frac{1}{2}\bh^\top
\widehat{\bOmega}^{-1}\bh
\right)
\left[
\sum_{i=0}^{2\lfloor m/2\rfloor}
\frac{1}{i!}
\left(
\sum_{k=2}^{m}
\frac{
\langle\ba_{\widehat{\btheta}}^{(2k)},
\bh^{\otimes 2k}\rangle
}{
(2k)!\,n^{k-1}
}
\right)^i
+
\mO\left(
\frac{\|\bh\|^{4m}\vee1}{n^m}
\right)
\right],
\end{align}
The upper summation limit
$2\lfloor m/2\rfloor$ is chosen as the smallest even
integer no smaller than $m-1$, thereby ensuring that
the resulting Taylor polynomial is strictly positive.
This positivity property is important for ensuring
that the resulting approximation defines a valid
density after normalization. Combining
\eqref{eq:higher_order_odd_expansion} and
\eqref{eq:higher_order_even_expansion} with
\eqref{eq:higher_order_symmetrized_expansion}, we obtain
\begin{align}
\label{eq:higher_order_combined_expansion}
&
\frac{1}{2}
\Big[
\exp\left\{
\tilde{\ell}_n(\widehat{\btheta}+\bh/\sqrt{n})
-\tilde{\ell}_n(\widehat{\btheta})
\right\}
+
\exp\left\{
\tilde{\ell}_n(\widehat{\btheta}-\bh/\sqrt{n})
-\tilde{\ell}_n(\widehat{\btheta})
\right\}
\Big]\nonumber\\
&=
\exp\left(
-\frac{1}{2}\bh^\top
\widehat{\bOmega}^{-1}\bh
\right)
\left[
\sum_{i=0}^{2\lfloor m/2\rfloor}
\frac{1}{i!}
\left(
\sum_{k=2}^{m}
\frac{
\langle\ba_{\widehat{\btheta}}^{(2k)},
\bh^{\otimes 2k}\rangle
}{
(2k)!\,n^{k-1}
}
\right)^i
+
\mO\left(
\frac{\|\bh\|^{4m}\vee1}{n^m}
\right)
\right] \nonumber\\
&\quad\times
\left[
\sum_{j=0}^{m-1}
\frac{1}{(2j)!}
\left(
\sum_{k=1}^{m-j-1}
\frac{
\langle\ba_{\widehat{\btheta}}^{(2k+1)},
\bh^{\otimes(2k+1)}\rangle
}{
(2k+1)!\,n^{(2k-1)/2}
}
\right.+
\left.
\frac{
\langle
\ell_{n,\widehat{\btheta}}^{(2m-2j+1)}/n,
\bh^{\otimes(2m-2j+1)}
\rangle
}{
(2m-2j+1)!\,n^{(2m-2j-1)/2}
}
\right)^{2j}
+
\mO\left(
\frac{\|\bh\|^{6m}\vee1}{n^m}
\right)
\right]\nonumber\\
&\quad\times
\left[
1+
\mO\left(
\frac{\|\bh\|^{2m+2}\vee1}{n^m}
\right)
\right],\nonumber\\
&=
\exp\left(-\frac{1}{2}\bh^\top\widehat{\bOmega}^{-1}\bh\right)
\Bigg[
\sum_{j=0}^{m-1}
\sum_{i=0}^{2\lfloor m/2\rfloor}
\frac{1}{(2j)!\,i!}
\left(
\sum_{k=2}^{m}
\frac{\langle\ba_{\widehat{\btheta}}^{(2k)},\bh^{\otimes 2k}\rangle}
{(2k)!\,n^{k-1}}
\right)^i
\nonumber\\
&\qquad\times
\left(
\sum_{k=1}^{m-j-1}
\frac{\langle\ba_{\widehat{\btheta}}^{(2k+1)},\bh^{\otimes(2k+1)}\rangle}
{(2k+1)!\,n^{(2k-1)/2}}
+
\frac{\langle\ell_{n,\widehat{\btheta}}^{(2m-2j+1)}/n,
\bh^{\otimes(2m-2j+1)}\rangle}
{(2m-2j+1)!\,n^{(2m-2j-1)/2}}
\right)^{2j}
+
\mO\left(\frac{\|\bh\|^{6m}\vee1}{n^m}\right)
\Bigg].
\end{align}
Next, consider the products of the even- and odd-order expansions
in \eqref{eq:higher_order_combined_expansion}. By the derivative
bounds in Assumption~\ref{ass:bound1}, uniformly over
$\bh\in\widetilde{\bK}_n$, we have
\begin{align*}
&
\left(
\sum_{k=2}^{m}
\frac{\langle\ba_{\widehat{\btheta}}^{(2k)},\bh^{\otimes 2k}\rangle}
{(2k)!\,n^{k-1}}
\right)^i
\left(
\sum_{k=1}^{m-j-1}
\frac{\langle\ba_{\widehat{\btheta}}^{(2k+1)},\bh^{\otimes(2k+1)}\rangle}
{(2k+1)!\,n^{(2k-1)/2}}
+
\frac{\langle\ell_{n,\widehat{\btheta}}^{(2m-2j+1)}/n,
\bh^{\otimes(2m-2j+1)}\rangle}
{(2m-2j+1)!\,n^{(2m-2j-1)/2}}
\right)^{2j}\\
&=
\mO\left(\frac{\|\bh\|^{4i}\vee1}{n^i}\right)
\times
\mO\left(\frac{\|\bh\|^{6j}\vee1}{n^j}\right)\\
&=
\mO\left(\frac{\|\bh\|^{4i+6j}\vee1}{n^{i+j}}\right)\\
&=
\mO\left(
\left(\frac{\|\bh\|^6\vee1}{n}\right)^{i+j}
\right).
\end{align*}
A sufficient condition for the above product
to be absorbed into the remainder of order
$\mO((\|\bh\|^{6m}\vee1)/n^m)$ is $i+j\geq m$.
Consequently, for each $j=0,\ldots,m-1$, we truncate the summation
with respect to $i$ at $2\lfloor(m-j)/2\rfloor$, which is the
smallest even integer no smaller than $m-j-1$. Hence, we obtain
\begin{align}
\label{eq:truncate_combinate}
    &
\frac{1}{2}
\Big[
\exp\left\{
\tilde{\ell}_n(\widehat{\btheta}+\bh/\sqrt{n})
-\tilde{\ell}_n(\widehat{\btheta})
\right\}
+
\exp\left\{
\tilde{\ell}_n(\widehat{\btheta}-\bh/\sqrt{n})
-\tilde{\ell}_n(\widehat{\btheta})
\right\}
\Big]\nonumber\\
&=
\exp\left(-\frac{1}{2}\bh^\top\widehat{\bOmega}^{-1}\bh\right)
\Bigg[
\sum_{j=0}^{m-1}
\sum_{i=0}^{2\lfloor(m-j)/2\rfloor}
\frac{1}{(2j)!\,i!}
\left(
\sum_{k=2}^{m}
\frac{\langle\ba_{\widehat{\btheta}}^{(2k)},\bh^{\otimes 2k}\rangle}
{(2k)!\,n^{k-1}}
\right)^i
\nonumber\\
&\qquad\times
\left(
\sum_{k=1}^{m-j-1}
\frac{\langle\ba_{\widehat{\btheta}}^{(2k+1)},\bh^{\otimes(2k+1)}\rangle}
{(2k+1)!\,n^{(2k-1)/2}}
+
\frac{\langle\ell_{n,\widehat{\btheta}}^{(2m-2j+1)}/n,
\bh^{\otimes(2m-2j+1)}\rangle}
{(2m-2j+1)!\,n^{(2m-2j-1)/2}}
\right)^{2j}
+
\mO\left(\frac{\|\bh\|^{6m}\vee1}{n^m}\right)
\Bigg], \nonumber \\
&=
\exp\left(-\frac{1}{2}\bh^\top\widehat{\bOmega}^{-1}\bh\right)
\left[
f_m(\bh)+\mO\left(\frac{\|\bh\|^{6m}\vee1}{n^m}\right)
\right],\nonumber\\
&=
\exp\left(-\frac{1}{2}\bh^\top\widehat{\bOmega}^{-1}\bh\right)
f_m(\bh)
\left[
1+\mO\left(\frac{\|\bh\|^{6m}\vee1}{n^m}\right)
\right],
\end{align}
where the last equality follows from the fact that
$f_m(\bh)=1+\mo(1)$ uniformly over $\widetilde{\bK}_n$,
and hence $f_m(\bh)$ is uniformly bounded away from zero
for sufficiently large $n$, on an event denoted by
$\widetilde{A}_{n,8}$ with
$P_0^n(\widetilde{A}_{n,8})=1-o(1)$.

Finally, using $\log(1+x)=O(x)$ as $x\to0$, we obtain
\[
\tilde{r}_{n,m}(\bh)
=
\mO\left(\frac{\|\bh\|^{6m}\vee1}{n^m}\right)
\]
uniformly over $\bh\in\widetilde{\bK}_n$. Consequently,
\[
\tilde{r}_{n,m}
=
\sup_{\bh\in\widetilde{\bK}_n}|\tilde{r}_{n,m}(\bh)|
=
O_{P_0^n}\left(\frac{M_n^{6m}d^{3m}}{n^m}\right).
\]
The above bounds are established on the event
$\widetilde{A}_{n,7}\cap\widetilde{A}_{n,8}$.
The corresponding unconditional stochastic bounds follow from
$P_0^n(\widetilde{A}_{n,7}\cap\widetilde{A}_{n,8}))=1 - o(1)$.
This completes the proof.

\end{proof}

\begin{lemma}
\label{lemma: posterior tail moment bound}
Let $m\geq1$ be a fixed integer and let $\nu>0$ be
arbitrary but fixed. Let $\bh=\sqrt{n}(\btheta-\hat{\btheta})$,
where $\hat{\btheta}$ denotes the posterior mode, and define $\widetilde{\bK}_n
=\{\bh\in\mathbb{R}^d:\|\bh\|<2M_n\sqrt{d}\}$, where $M_n=\sqrt{c_0\log n}$ for some sufficiently large
constant $c_0>0$. Suppose that
Assumptions~\ref{ass:prior_bound}--\ref{ass:mode},
\ref{ass:prior_tail}, \ref{ass:prior_second_moment}
and~\ref{ass:bound1} hold, with
Assumption~\ref{ass:bound1} replaced by
Assumption~\ref{ass:bound} when $m=1$.
If $d=o(n/\log n)$, then
\begin{equation*}
\int_{\widetilde{\bK}_n^c}
\|\bh\|^{2 \vee M}\bar\pi_{n,\hat{\btheta}}(\bh)\,d\bh
=\mo(n^{-\nu}).
\end{equation*}
\end{lemma}

\begin{proof}
    Since $\widetilde{\bK}_n^c$ is symmetric about $\mathbf{0}$
and $\|\bh\|^{2 \vee M}$ is an even function, we have
\begin{align*}
\int_{\widetilde{\bK}_n^c}
\|\bh\|^{2 \vee M}\bar\pi_{n,\hat{\btheta}}(\bh)\,d\bh
&=
\frac{1}{2}\int_{\widetilde{\bK}_n^c}
\|\bh\|^{2 \vee M}\{\pi_n(\bh)+\pi_n(-\bh)\}\,d\bh\\
&=
\int_{\widetilde{\bK}_n^c}
\|\bh\|^{2 \vee M}\pi_n(\bh)\,d\bh,
\end{align*}
where the last equality follows from the change of
variables $\bh\mapsto-\bh$.
Moreover, evaluating the bound in
Assumption~\ref{ass:prior_tail} at $\bh=\mathbf{0}$ yields $\left|\log\bar\pi_{n,\hat{\btheta}}(\mathbf{0})\right|
\leq 1$. Consequently,
\begin{equation}
\label{eq:bound_posteriorzero}
\pi_n(\mathbf{0})
=\bar\pi_{n,\hat{\btheta}}(\mathbf{0})
\leq e.
\end{equation}
Define the two regions
\[
I_{\bh,1}
=\{\bh:2M_n\sqrt{d}\leq\|\bh\|<\delta_0\sqrt{n}\},
\qquad
I_{\bh,2}
=\{\bh:\|\bh\|\geq\delta_0\sqrt{n}\},
\]
where $\delta_0>0$ is a fixed constant to be specified below.
Since $d=o(n/\log n)$, we have
$2M_n\sqrt{d}<\delta_0\sqrt{n}$ for all sufficiently large
$n$. Consequently, $\widetilde{\bK}_n^c$ can be partitioned
into the two disjoint regions $I_{\bh,1}$ and $I_{\bh,2}$,
and we control the corresponding integrals separately.
We first consider the far-tail region $I_{\bh,2}$. By Assumption~\ref{ass:mode} and Markov's inequality,
\[
P_0^n\left(
\|\hat{\btheta}-\btheta_0\|>\frac{\delta_0}{2}
\right)
\leq
\frac{4}{\delta_0^2}
\mathbb{E}_0^n\|\hat{\btheta}-\btheta_0\|^2
=\mathcal{O}(d/n)=o(1).
\]
Consequently, defining the event
\[
\widetilde{B}_{n,1}
:=
\left\{
\|\hat{\btheta}-\btheta_0\|<\frac{\delta_0}{2}
\right\},
\]
we have $P_0^n(\widetilde{B}_{n,1})=1-o(1)$.
On $\widetilde{B}_{n,1}$, for any $\bh\in I_{\bh,2}$,
the relation $\bh=\sqrt{n}(\btheta-\hat{\btheta})$
and the reverse triangle inequality yield
\begin{equation}
\label{eq:conditon_normtheta0}
\|\btheta-\btheta_0\|
\geq
\|\btheta-\hat{\btheta}\|
-\|\hat{\btheta}-\btheta_0\|
>
\delta_0-\frac{\delta_0}{2}
=\frac{\delta_0}{2}.
\end{equation}

Applying Assumption~\ref{ass:global_seperation} with the
auxiliary sequence $(\delta_0/2)\sqrt{n/d}\to\infty$,
we define the event
\begin{equation*}
\widetilde{B}_{n,2}
:=
\left\{
\sup_{\|\btheta-\btheta_0\|>\delta_0/2}
\frac{\ell_n(\btheta)-\ell_n(\btheta_0)}{n}
<
-\frac{c_1\delta_0^2}{4}
\right\},
\end{equation*}
for some constant $c_1>0$, such that
$P_0^n(\widetilde{B}_{n,2})=1-o(1)$.
Consequently, on $\widetilde{B}_{n,2}$, uniformly over
$\|\btheta-\btheta_0\|>\delta_0/2$, we have
\[
\frac{L_n(\btheta)}{L_n(\btheta_0)}
<
\exp\left(-\frac{c_1\delta_0^2n}{4}\right).
\]
Furthermore, since $\hat{\btheta}$ is the posterior mode,
\[
\pi(\hat{\btheta})L_n(\hat{\btheta})
\geq
\pi(\btheta_0)L_n(\btheta_0).
\]
Combining these results with~\eqref{eq:bound_posteriorzero},
on the event $\widetilde{B}_{n,1}\cap\widetilde{B}_{n,2}$,
we obtain, for almost every $\bh\in I_{\bh,2}$,
\begin{align*}
\pi_n(\bh)
&=
\pi_n(\mathbf{0})
\frac{\pi(\btheta)L_n(\btheta)}
{\pi(\hat{\btheta})L_n(\hat{\btheta})}\\
&\leq
e\frac{\pi(\btheta)L_n(\btheta)}
{\pi(\btheta_0)L_n(\btheta_0)}\\
&<
\exp\left(1-\frac{c_1\delta_0^2n}{4}\right)
\frac{\pi(\btheta)}{\pi(\btheta_0)}.
\end{align*}
Therefore, on the event
$\widetilde{B}_{n,1}\cap\widetilde{B}_{n,2}$,
using the change of variables
$\bh=\sqrt{n}(\btheta-\hat{\btheta})$ with
$d\bh=n^{d/2}d\btheta$, we obtain
\begin{align*}
&\int_{I_{\bh,2}}\|\bh\|^{2 \vee M}\pi_n(\bh)\,d\bh\\
&\quad\leq
\frac{n^{\frac{d +( 2 \vee M)}{2}}e^{1-c_1\delta_0^2n/4}}{\pi(\btheta_0)}
\int_\Theta
\|\btheta-\hat{\btheta}\|^{2 \vee M}\pi(\btheta)\,d\btheta\\
&\quad\leq
\frac{2^{2 \vee M - 1}n^{\frac{d + ( 2 \vee M)}{2}}e^{1-c_1\delta_0^2n/4}}{\pi(\btheta_0)}
\left\{
\int_\Theta
\|\btheta-\btheta_0\|^{2 \vee M}\pi(\btheta)\,d\btheta
+\|\hat{\btheta}-\btheta_0\|^{2 \vee M}
\right\}\\
&\quad\leq
C_7 n^{\frac{d + ( 2 \vee M)}{2}}e^{1-c_1\delta_0^2n/4}
\frac{
1+\int_\Theta
\|\btheta-\btheta_0\|^{2 \vee M}\pi(\btheta)\,d\btheta
}{
\pi(\btheta_0)
},
\end{align*}
where the last inequality follows from the definition of
$\widetilde{B}_{n,1}$, with
$C_7=2^{( 2 \vee M) - 1}\max\{1,(\delta_0/2)^{2 \vee M}\}$.
By Assumption~\ref{ass:prior_second_moment},  we have
\begin{align*}
\frac{
1+\int_\Theta
\|\btheta-\btheta_0\|^{M\vee2}\pi(\btheta)\,d\btheta
}{
\pi(\btheta_0)
}
&\leq
\{1+\mathcal{O}(d^\zeta)\}\exp(C_6d)\\
&=
\exp\{C_6d+\mathcal{O}(\log(1+d))\}\\
&=
\exp\{\mathcal{O}(d)\}\\
&=
\exp\{o(n)\},
\end{align*}
where the last equality follows from $d=o(n/\log n)$,
which implies $d=o(n)$.
Moreover, we have
\[
n^{\frac{d + ( 2 \vee M)}{2}}
=\exp\{^{\frac{d + ( 2 \vee M)}{2}}\log n\}
=\exp\{o(n)\}.
\]
Consequently, on
$\widetilde{B}_{n,1}\cap\widetilde{B}_{n,2}$,
\[
\int_{I_{\bh,2}}\|\bh\|^{M\vee2}\pi_n(\bh)\,d\bh
\leq
\exp\left\{-\frac{c_1\delta_0^2n}{4}+o(n)\right\}
=o(n^{-\nu}),
\]
for any fixed $\nu>0$.
Since the upper bound is deterministic and
$P_0^n(\widetilde{B}_{n,1}\cap\widetilde{B}_{n,2})
=1-o(1)$, it follows that
\begin{equation}
\label{eq:far_tail_second_moment}
\int_{I_{\bh,2}}\|\bh\|^{M\vee2}\pi_n(\bh)\,d\bh
=\mo(n^{-\nu}).
\end{equation}

We next consider the intermediate region $I_{\bh,1}$.
Throughout this part of the proof, we work on the event
$\widetilde{A}_{n,5}$ when $m=1$ and on the event
$\widetilde{A}_{n,0}\cap\widetilde{A}_{n,7}$ when $m\geq2$.
Let $\tilde{\ell}_n(\btheta)=\ell_n(\btheta)+\log\pi(\btheta)$
and recall that
$\widehat{\bOmega}^{-1}=\bJ_{\hat{\btheta}}/n
=-\tilde{\ell}_n^{(2)}(\hat{\btheta})/n$.
To establish a quadratic upper bound on the local
log-posterior, choose $\delta_0>0$ sufficiently small
such that $\delta_0<\delta$ and $L\delta_0\leq\bar\eta_1/8$,
where $\delta$ denotes the radius of the neighbourhood
specified in Assumption~\ref{ass:bound} or
Assumption~\ref{ass:bound1}.
By the mean value theorem and the uniform boundedness
conditions on the derivative tensors in
Assumption~\ref{ass:bound1}, or Assumption~\ref{ass:bound}
when $m=1$, uniformly over
$\|\btheta-\hat{\btheta}\|\leq\delta_0$, we have
\begin{align*}
&\left\|
\tilde{\ell}_n^{(2)}(\btheta)/n
+\widehat{\bOmega}^{-1}
\right\|\\
&\quad=
\left\|
\{\tilde{\ell}_n^{(2)}(\btheta)
-\tilde{\ell}_n^{(2)}(\hat{\btheta})\}/n
\right\|\\
&\quad\leq
\left\|
\{\ell_n^{(2)}(\btheta)
-\ell_n^{(2)}(\hat{\btheta})\}/n
\right\|
+
\left\|
\{(\log\pi)^{(2)}(\btheta)
-(\log\pi)^{(2)}(\hat{\btheta})\}/n
\right\|\\
&\quad\leq
L\|\btheta-\hat{\btheta}\|+2L/n\\
&\quad\leq
L\delta_0+2L/n
\leq\bar\eta_1/4,
\end{align*}
where the last inequality follows from the choice of
$\delta_0$ and the fact that $2L/n\leq\bar\eta_1/8$
for all sufficiently large $n$.
Combining this bound with the eigenvalue condition
$\lambda_{\min}(\widehat{\bOmega}^{-1})>\bar\eta_1$
yields
\begin{align*}
\bh^\top\tilde{\ell}_n^{(2)}(\btheta)\bh/n
&\leq
-\bh^\top\widehat{\bOmega}^{-1}\bh
+\bar\eta_1\|\bh\|^2/4\\
&\leq
-3\bar\eta_1\|\bh\|^2/4.
\end{align*}
Consequently, a second-order Taylor expansion around
$\hat{\btheta}$, together with the maximality of the
posterior mode, yields
\begin{align*}
&\tilde{\ell}_n(\hat{\btheta}+\bh/\sqrt{n})
-\tilde{\ell}_n(\hat{\btheta})\\
&\quad\leq
\frac{1}{2n}
\bh^\top\tilde{\ell}_n^{(2)}
(\hat{\btheta}+t\bh/\sqrt{n})\bh\\
&\quad\leq
-3\bar\eta_1\|\bh\|^2/8,
\end{align*}
for any $\|\bh\|\leq\delta_0\sqrt{n}$ and some
$t\in(0,1)$, where the last inequality follows from
the preceding uniform Hessian bound.
Combining this result with~\eqref{eq:bound_posteriorzero},
we obtain the following Gaussian-type upper bound
on the posterior density,
\begin{align*}
\pi_n(\bh)
&=
\pi_n(\mathbf{0})
\exp\left\{
\tilde{\ell}_n(\hat{\btheta}+\bh/\sqrt{n})
-\tilde{\ell}_n(\hat{\btheta})
\right\}\\
&\leq
e\exp\left(-3\bar\eta_1\|\bh\|^2/8\right).
\end{align*}
This bound enables us to control the posterior second
moment over $I_{\bh,1}$ through Gaussian moment
calculations. Specifically, we have
\begin{align*}
&\int_{I_{\bh,1}}\|\bh\|^{M\vee2}\pi_n(\bh)\,d\bh\\
&\quad\leq
e\int_{\|\bh\|\geq2M_n\sqrt{d}}
\|\bh\|^{M\vee2}
\exp\left(-3\bar\eta_1\|\bh\|^2/8\right)\,d\bh\\
&\quad\leq
e\exp(-\bar\eta_1M_n^2d)
\int_{\mathbb{R}^d}
\|\bh\|^{M\vee2}
\exp\left(-\bar\eta_1\|\bh\|^2/8\right)\,d\bh\\
&\quad=
e\left(\frac{8\pi}{\bar\eta_1}\right)^{d/2}
n^{-\bar\eta_1c_0d}
\mathbb{E}[\|\boldsymbol{Z}\|^{M\vee2}],
\end{align*}
where $\boldsymbol{Z}\sim
N_d(\mathbf{0},4\mathbf{I}_d/\bar\eta_1)$,
the second inequality follows by splitting the
exponential term and using $\|\bh\|^2\geq4M_n^2d$,
and the last equality follows from the Gaussian density
representation and $M_n^2=c_0\log n$. Since $(M\vee2)/2\geq1$, Jensen's inequality yields
\begin{align*}
\mathbb{E}[\|\boldsymbol{Z}\|^{M\vee2}]
&=
d^{(M\vee2)/2}
\mathbb{E}\left[
\left(\frac{1}{d}\sum_{j=1}^d Z_j^2\right)^{(M\vee2)/2}
\right]\\
&\leq
d^{(M\vee2)/2}\frac{1}{d}
\sum_{j=1}^d\mathbb{E}[|Z_j|^{M\vee2}]\\
&=
d^{(M\vee2)/2}\mathbb{E}[|Z_1|^{M\vee2}]\\
&=\mathcal{O}(d^{(M\vee2)/2}),
\end{align*}
where the last equality follows from the finiteness of
Gaussian moments and the fact that $M$ is fixed.
Consequently, using $d\leq2^d$, we obtain
\begin{align*}
&\int_{I_{\bh,1}}\|\bh\|^{M\vee2}\pi_n(\bh)\,d\bh\\
&\quad\leq
C_8 d^{(M\vee2)/2}
\left(\frac{8\pi}{\bar\eta_1}\right)^{d/2}
n^{-\bar\eta_1c_0d}\\
&\quad\leq
C_8\left\{
2^{(M\vee2)/2}
\left(\frac{8\pi}{\bar\eta_1}\right)^{1/2}
n^{-\bar\eta_1c_0}
\right\}^{d}\\
&\quad=\mathcal{O}(n^{-\bar\eta_1c_0})
=o(n^{-\nu}),
\end{align*}
provided that $c_0>\nu/\bar\eta_1$, where $C_8>0$
is a constant independent of $n$ and $d$. The first
equality follows from $d\geq1$ and the expression
inside the braces being smaller than one for all
sufficiently large $n$. Since the preceding deterministic bound holds on
events whose $P_0^n$-probabilities tend to one, we conclude
that
\begin{equation}
\label{eq:intermediate_tail_second_moment}
\int_{I_{\bh,1}}\|\bh\|^{M\vee2}\pi_n(\bh)\,d\bh
=\mo(n^{-\nu}).
\end{equation}
Finally, combining the bounds for the intermediate and
far-tail regions in~\eqref{eq:intermediate_tail_second_moment}
and~\eqref{eq:far_tail_second_moment}, respectively,
and recalling the symmetry argument above, we obtain
\begin{align*}
\int_{\widetilde{\bK}_n^c}
\|\bh\|^{M\vee2}\bar\pi_{n,\hat{\btheta}}(\bh)\,d\bh
&=
\int_{\widetilde{\bK}_n^c}
\|\bh\|^{M\vee2}\pi_n(\bh)\,d\bh\\
&=
\sum_{j=1}^2
    \int_{I_{\bh,j}}\|\bh\|^{M\vee2}\pi_n(\bh)\,d\bh\\
&=\mo(n^{-\nu}),
\end{align*}
which establishes the desired posterior tail moment bound.
\end{proof}

\end{document}